\documentclass[11pt]{amsart}

\pdfoutput=1

\usepackage[T1]{fontenc}
\usepackage{lmodern}

\usepackage[text={420pt,660pt},centering]{geometry}

\usepackage{esint,amssymb}
\usepackage{graphicx}
\usepackage{MnSymbol}
\usepackage{mathtools}
\usepackage[colorlinks=true, pdfstartview=FitV, linkcolor=blue, citecolor=blue, urlcolor=blue,pagebackref=false]{hyperref}
\usepackage{orcidlink}
\usepackage{microtype}

\usepackage{bm}
\usepackage{dsfont}
\usepackage{mathrsfs}
\usepackage{xcolor}

\usepackage{caption}

\newtheorem{proposition}{Proposition}
\newtheorem{theorem}[proposition]{Theorem}
\newtheorem{lemma}[proposition]{Lemma}

\theoremstyle{remark}
\newtheorem{remark}[proposition]{Remark}

\theoremstyle{definition}

\numberwithin{equation}{section}
\numberwithin{proposition}{section}

\newcommand{\Z}{\mathbb{Z}}

\newcommand{\R}{\mathbb{R}}

\newcommand{\ep}{\varepsilon}

\renewcommand{\le}{\leqslant}
\renewcommand{\ge}{\geqslant}

\renewcommand{\bar}{\overline}

\renewcommand{\tilde}{\widetilde}

\renewcommand{\hat}{\widehat}

\newcommand{\Ll}{\left}
\newcommand{\Rr}{\right}
\renewcommand{\d}{\mathrm{d}}
\newcommand{\dr}{\partial}
\newcommand{\1}{\mathbf{1}}

\newcommand{\mcl}{\mathcal}
\newcommand{\msf}{\mathsf}

\newcommand{\al}{\alpha}
\newcommand{\be}{\beta}
\newcommand{\ga}{\gamma}
\newcommand{\de}{\delta}
\newcommand{\si}{\sigma}

\DeclareMathOperator{\tr}{tr}

\newcommand{\E}{\mathbb{E}}
\renewcommand{\P}{\mathbb{P}}
\newcommand{\Id}{\mathrm{Id}}
\newcommand{\SK}{\mathrm{SK}}
\newcommand{\link}{\mathrm{link}}
\newcommand{\op}{\mathrm{op}}
\DeclareMathOperator{\diag}{diag}
\DeclareMathOperator{\Var}{Var}
\DeclareMathOperator{\Cov}{Cov}
\DeclareMathOperator{\Sp}{Sp}

\begin{document}

\author[Enzo Marinari]{Enzo Marinari}
\address[Enzo Marinari]{Dipartimento di Fisica, Sapienza Università di Roma, Rome, Italy}

\author[Jean-Christophe Mourrat]{Jean-Christophe Mourrat\,\orcidlink{0000-0002-2980-725X}}
\address[Jean-Christophe Mourrat]{Department of Mathematics, ENS Lyon and CNRS, Lyon, France}

\author[Giorgio Parisi]{Giorgio Parisi}
\address[Giorgio Parisi]{International Research Center of Complexity Sciences, Hangzhou International Innovation Institute, Beihang University, Hangzhou, China\newline
Dipartimento di Fisica, Sapienza Università di Roma, Rome, Italy\newline
CNR-Nanotec, Rome Unit, and INFN, Sezione di Roma, Rome, Italy}

\date{}

\title{The Edwards--Anderson model in large dimension}

\begin{abstract}
We compare the free energy of the Edwards--Anderson spin glass with no external field with that of the Sherrington--Kirkpatrick model. For the nearest-neighbor model on the discrete torus $(\mathbb{Z}/L\mathbb{Z})^D$ with $D \ge 3$ at inverse temperature $\beta$, we show that the two free energies differ by at most $(\frac 3 2 + 6 \beta^2) \sqrt{\log D/D}$, uniformly over $L \ge 3$. For every finite vertex-transitive graph of degree $z$, we also show that the two free energies differ by at most $(\frac 3 2 + 4 \beta^2) \, z^{-1/5}$. 
\end{abstract}

\maketitle

%
%
%
%
%
%

\section{Introduction}\label{s.intro}

The Edwards--Anderson model \cite{edwards1975theory} is the basic example of a spin glass with short-range interactions: Ising spins are attached to the vertices of a graph, typically a large box of $\Z^D$, and neighboring spins interact through independent random couplings. The Sherrington--Kirkpatrick model \cite{sherrington1975solvable} is its mean-field analogue, in which every pair of spins interacts. One expects the mean-field model to give an accurate description of the short-range model when the dimension $D$ is large; see for instance \cite{georges1990low}. This was recently shown in \cite{aronow2026parisi}, for the model with (or without) external field: the free energy of the Edwards--Anderson model on $(\Z/L\Z)^D$ converges to that of the Sherrington--Kirkpatrick model with the same external field as $D$ tends to infinity, uniformly over $L$; moreover, the same holds for the ground-state energy. In this paper, we give a simpler proof of the convergence of the free energy in the special case without external field, and we obtain explicit rates of convergence. On the discrete torus of dimension~$D \ge 3$, we show that, at every inverse temperature $\be$, the free energies of the two models differ by at most $(\frac 3 2 + 6 \be^2) \sqrt{\log D/D}$, uniformly over the side length of the torus. More generally, on an arbitrary finite vertex-transitive graph of degree $z$, we show that they differ by at most $(\frac 3 2 + 4 \be^2) \, z^{-1/5}$.

Let us define the models precisely. Let $G = (\mcl V, \mcl E)$ be a finite simple graph with $N$ vertices. We assume that $G$ is vertex-transitive, that is, for every pair of vertices $i,j \in \mcl V$, there exists an automorphism of $G$ that maps $i$ to $j$. In particular, all the vertices of~$G$ have the same degree, which we denote by $z$, and we assume that $z \ge 1$. We write $\Sigma_N := \{-1,1\}^{\mcl V}$ for the set of spin configurations. Let $(g_{ij})_{\{i,j\} \in \mcl E}$ be independent standard Gaussian random variables. The Hamiltonian of the Edwards--Anderson model on $G$ is
\begin{equation}\label{e.def.HG}
 H_G(\si) := \frac{1}{\sqrt z} \sum_{\{i,j\} \in \mcl E} g_{ij} \, \si_i \si_j, \qquad \si \in \Sigma_N,
\end{equation}
and for every $\be \ge 0$, we define its free energy by
\begin{equation}\label{e.def.FG}
 F_G(\be) := -\frac 1 N \, \E \log \sum_{\si \in \Sigma_N} \exp \bigl( \be H_G(\si) \bigr).
\end{equation}
We compare this model with the Sherrington--Kirkpatrick model on the same set of vertices. Let $(g'_{ij})$ be independent standard Gaussian random variables indexed by the unordered pairs $\{i,j\}$ of distinct elements of $\mcl V$, and let
\begin{equation}\label{e.def.SK}
 H_{\SK,N}(\si) := \frac{1}{\sqrt N} \sum_{\{i,j\}} g'_{ij} \, \si_i \si_j, \qquad \si \in \Sigma_N,
\end{equation}
where the sum is over all unordered pairs of distinct vertices. We define the free energy $F_{\SK,N}(\be)$ of this model as in \eqref{e.def.FG}, with $H_G$ replaced by $H_{\SK,N}$. The normalizations are such that the two Hamiltonians have essentially the same variance: for every $\si \in \Sigma_N$, the variance of $H_G(\si)$ is $N/2$, and that of $H_{\SK,N}(\si)$ is $(N-1)/2$. The quantity $F_{\SK,N}(\be)$ depends on the graph $G$ only through its number of vertices, and it is shown in \cite{guerra2002thermodynamic} that the limit
\begin{equation}  
\label{e.SK.limit}
 F_\SK(\be) := \lim_{N \to \infty} F_{\SK,N}(\be)
\end{equation}
exists. Its value is given by the Parisi formula, which was proposed in \cite{parisi1979infinite, parisi1980sequence} and proved in \cite{guerra2003broken, talagrand2006parisi}; see also \cite{panchenko2013sherrington}.

Our first main result concerns the lattice case. For integers $D \ge 1$ and $L \ge 3$, let $G_L^D$ denote the nearest-neighbor graph on the discrete torus $(\Z/L\Z)^D$, in which two vertices are neighbors if and only if they differ in exactly one coordinate, by $\pm 1$. This graph is vertex-transitive, with $N = L^D$ vertices and degree $z = 2D$.

\begin{theorem}[Discrete torus]\label{t.torus}
For all integers $D \ge 3$ and $L \ge 3$ and every $\be \ge 0$, we have, with $N := L^D$,
\begin{equation}\label{e.torus}
 \bigl| F_{G_L^D}(\be) - F_{\SK,N}(\be) \bigr|
 \le \Ll( \frac 3 2 + 6 \be^2 \Rr) \sqrt{\frac{\log D}{D}}.
\end{equation}
In particular,
\begin{equation}\label{e.torus.limit}
 \limsup_{L \to \infty} \, \bigl| F_{G_L^D}(\be) - F_\SK(\be) \bigr|
 \le \Ll( \frac 3 2 + 6 \be^2 \Rr) \sqrt{\frac{\log D}{D}}.
\end{equation}
\end{theorem}

For every fixed $D$, the limit of $F_{G_L^D}(\be)$ as $L$ tends to infinity exists, and it coincides with the infinite-volume free energy of the Edwards--Anderson model on $\Z^D$ with free boundary conditions; see \cite{contucci2004monotonicity, contucci2004surface}. The estimate \eqref{e.torus.limit} is thus a bound on the difference between the free energy of the Edwards--Anderson model on $\Z^D$ and that of the Sherrington--Kirkpatrick model.

Our second main result applies to every vertex-transitive graph.

\begin{theorem}[Vertex-transitive graphs]\label{t.general}
For every finite simple vertex-transitive graph~$G$ with $N$ vertices and degree $z \ge 1$, and every $\be \ge 0$, we have
\begin{equation}\label{e.general}
 \bigl| F_G(\be) - F_{\SK,N}(\be) \bigr| \le \Ll( \frac 3 2 + 4 \be^2 \Rr) z^{-1/5}.
\end{equation}
\end{theorem}

Besides vertex transitivity, the proof of Theorem~\ref{t.general} uses the structure of the graph only through its degree. In Proposition~\ref{p.general} below, we give a more general estimate, in which the degree is replaced by the return probabilities of the simple random walk on $G$, and which leads to better exponents than $1/5$ for graphs with few short cycles; see Remark~\ref{r.short.cycles}. On the torus, the improvement provided by Theorem~\ref{t.torus} comes from the product structure of the graph, and this theorem is in fact a particular case of a statement about Cartesian powers, which we now describe. For a finite simple graph $\Gamma$ with vertex set $\mcl V_\Gamma$ and an integer $D \ge 1$, the $D$-th Cartesian power of $\Gamma$ is the graph $\Gamma^{\square D}$ with vertex set $\mcl V_\Gamma^D$, in which two vertices are neighbors if and only if they differ in exactly one coordinate, and their values at this coordinate are neighbors in $\Gamma$. If $\Gamma$ is vertex-transitive with degree $z_\Gamma$, then $\Gamma^{\square D}$ is vertex-transitive with degree $D z_\Gamma$. The torus $G_L^D$ is the $D$-th Cartesian power of the cycle of length $L$, and the $D$-th Cartesian power of the graph made of two vertices joined by an edge is the hypercube $\{0,1\}^D$. The Edwards--Anderson model on the hypercube was studied numerically in \cite{parisi1991numerical}, as a model that is expected to approach the Sherrington--Kirkpatrick model as $D$ tends to infinity.

\begin{theorem}[Cartesian powers]\label{t.cartesian}
Let $\Gamma$ be a finite simple vertex-transitive graph with degree at least $1$, let $D \ge 3$ be an integer, and let $N$ denote the number of vertices of $\Gamma^{\square D}$. For every $\be \ge 0$, we have
\begin{equation}\label{e.cartesian}
 \bigl| F_{\Gamma^{\square D}}(\be) - F_{\SK,N}(\be) \bigr|
 \le \Ll( \frac 3 2 + 6 \be^2 \Rr) \sqrt{\frac{\log D}{D}}.
\end{equation}
\end{theorem}


We do not expect the rates in Theorems~\ref{t.torus}, \ref{t.general} and~\ref{t.cartesian} to be optimal. In the other direction, the difference between the two free energies cannot decay faster than the inverse of the degree of the graph. Indeed, we show in Proposition~\ref{p.lower} that there exists a universal constant $C < +\infty$ such that, for every finite simple graph $G$ all of whose vertices have degree $z \ge 1$ and every $\be \ge 0$,
\begin{equation}\label{e.intro.lower}
 F_G(\be) \ge -\log 2 - \frac{\be^2}{4} + \frac{\be^4}{8z} - \frac{C \be^6}{z^2},
\end{equation}
while $F_\SK(\be) = -\log 2 - \be^2/4$ for every $\be \le 1$, see \cite{aizenman1987rigorous, comets1995sherrington}. For every fixed $\be \in (0,1]$, the difference $F_{G_L^D}(\be) - F_\SK(\be)$ is therefore at least of the order of $1/D$ when $D$ is large, uniformly over $L$. 

Let us also comment on our assumptions. The absence of an external field ensures that the model is invariant under spin flips. This symmetry is crucially used at one point of the argument, in order to remove a conditioning on a configuration sampled from the Gibbs measure; see the proof of Lemma~\ref{l.level.average}, and the end of \cite[Section~5.3]{boursier2026free} for a discussion of the difficulty that arises in the presence of an external field. Vertex transitivity is used to guarantee that the mean overlap between two replicas is the same at every site; see Lemma~\ref{l.mean.overlap}. Finally, the assumption that the couplings are Gaussian is used throughout, but it can be relaxed a posteriori, in the same way as for the Sherrington--Kirkpatrick model \cite{carmona2006universality, chatterjee2005simple}. In Proposition~\ref{p.universality}, we show that if the standard Gaussians $(g_{ij})$ in \eqref{e.def.HG} are replaced by independent copies of a random variable $J$ with mean zero, unit variance and a finite third absolute moment, then the free energy $F_G(\be)$ changes by at most
\begin{equation*}  
 \frac{\be^3}{12 \sqrt z} \Ll( \E \bigl[ |J|^3 \bigr] + 2 \Rr).
\end{equation*}
The estimates of Theorems~\ref{t.torus}, \ref{t.general} and~\ref{t.cartesian} therefore remain valid for such couplings, provided that this quantity is added to their right-hand sides. 

\medskip

\noindent \textbf{Proof ideas.} A natural way to compare the two free energies is to interpolate between the two Hamiltonians, by considering $\be \sqrt{s} \, H_G + \be \sqrt{1-s} \, H_{\SK,N}$ for $s \in [0,1]$ \cite{guerra2003broken, guerra2002thermodynamic}. The covariance of $H_G$ is $\frac N 2 R_\link$, and that of $H_{\SK,N}$ is $\frac N 2 R^2$ up to an additive constant, where $R$ denotes the overlap between two configurations, and $R_\link$ their link overlap; see~\eqref{e.def.overlaps}. Denoting by $u \in \{-1,1\}^{\mcl V}$ the vector of site overlaps between the two configurations, that is, their entrywise product, we have
\begin{equation*}  
 R^2 = \frac 1 N \, u \cdot \Pi u \quad \text{ and } \quad R_\link = \frac 1 N \, u \cdot K u,
\end{equation*}
where $\Pi$ is the orthogonal projection onto the constant vectors, and $K$ is the transition matrix of the simple random walk on $G$. By Gaussian integration by parts, the derivative in $s$ of the free energy of the interpolating model is, up to the factor $\be^2/4$, the average of $R_\link - R^2$ over two independent configurations sampled from the Gibbs measure, and over the disorder. The matrices $K$ and $\Pi$ both leave the constant vectors invariant. If the vector $u$ had small fluctuations around a constant vector, this derivative would therefore be small. However, at low temperature, the overlap between two independent configurations sampled from the Gibbs measure is not expected to concentrate.

To circumvent this difficulty, we  borrow a strategy introduced in \cite{aronow2026quantitative} to obtain a quantitative rate in the convergence of the free energy to its limit \eqref{e.SK.limit}, and we rely on the presentation of this idea given in \cite{boursier2026free}; see also \cite{chen2026formula, ho2026convergence}. The central object of study is an enriched free energy, which is usually defined by coupling the spins to a Gaussian field indexed by a Poisson--Dirichlet cascade, see for instance \cite[(6.53)]{dominguez2024statistical}. The equivalent formulation of \cite{aronow2026quantitative, boursier2026free, chen2026formula, chen2026simultaneous, ho2026convergence} that we use here does not involve any cascade. In this construction, the spins are coupled to an auxiliary random field, which is the terminal value of a diffusion process $(X_r)_{r \in [0,1]}$ with values in $\R^N$ called the branch. The strength of this field is measured by a parameter $\kappa > 0$, and we show in Lemma~\ref{l.field.cost} that the presence of this field changes the free energy by at most $\frac 3 2 \kappa$. The derivatives of the enriched free energy appearing in the interpolation argument can be expressed in terms of a family of Gibbs measures indexed by a level $r \in [0,1]$; in the cascade representation of the free energy, these Gibbs measures are obtained by conditioning on the overlap of the cascade variables \cite{boursier2026free}. The goal is then to leverage the coupling between the spins and the cascade variables to show that the overlap between two independent configurations sampled from the Gibbs measure at level $r$ concentrates. This would be consistent with the synchronization phenomenon of \cite{panchenko2015free}, as discussed in \cite{engler2026synchronization}. The mechanism for obtaining this, in \cite{aronow2026quantitative, boursier2026free, chen2026formula, ho2026convergence} and here, relies crucially on the observation that conditionally on one configuration sampled from the Gibbs measure, the law of the Gaussian data is log-concave, so that the Brascamp--Lieb inequality can be used to control the fluctuations. The conditioning is then removed using a symmetry of the model. Here this symmetry is the invariance under spin flips, and this is where the assumption that there is no external field is crucially used.

The concentration of the overlap $R$ alone is not sufficient for our purposes, since the link overlap $R_\link$ depends on the local structure of the vector $u$. Our main new ingredient is a matrix version of the concentration estimate. For each level $r$, we consider the covariance matrix of the vector $u$ of site overlaps between two independent configurations sampled from the Gibbs measure at level~$r$, where the randomness of the disorder and of the branch is also taken into account; and we denote by $V$ the integral of this matrix over $r \in [0,1]$. In Proposition~\ref{p.concentration}, we show that, for every $\de \in \{1,\frac 1 2, \frac 1 3, \ldots\}$,
\begin{equation}  
\label{e.matrix.ineq}
 V \preceq \frac{5}{2\kappa \de^2} \, \Id + E_\de,
\end{equation}
where the matrix $E_\de$ is positive semidefinite, and all its diagonal entries are at most $13 \de$. Moreover, vertex transitivity ensures that the mean of $u$ is a constant vector, which is cancelled by $K - \Pi$. As a consequence, we can rewrite the derivative in $s$ of the enriched free energy as $\frac{\be^2}{4N} \tr \bigl( (K-\Pi) V \bigr)$.

To estimate this trace, we decompose it along the eigenspaces of the matrix $K$. Let $\nu$ denote the empirical measure of the eigenvalues of $K$, counted with multiplicity. Using the matrix inequality \eqref{e.matrix.ineq} and the fact that the diagonal entries of $V$ are at most $1$, we show in Lemma~\ref{l.reduction} that
\begin{equation*}  
 \frac 1 N \Ll| \tr \bigl( (K-\Pi) V \bigr) \Rr| \le 13 \de + \int |\lambda| \, \d \mu(\lambda),
\end{equation*}
where $\mu$ is a measure on the set of eigenvalues of $K$ whose total mass is at most $1$, and which is bounded from above by $\frac{5}{2\kappa\de^2} \, \nu$. The integral on the right-hand side is therefore small as soon as most of the eigenvalues of $K$ are small. For Theorem~\ref{t.general}, we use the Cauchy--Schwarz inequality and the fact that the second moment of $\nu$ is $N^{-1} \tr K^2 = 1/z$ to bound this integral by a multiple of $(\kappa \de^2 z)^{-1/2}$. Balancing this term with $\de$ and with the cost $\kappa$ of the auxiliary field leads to the exponent $1/5$. For Theorems~\ref{t.torus} and~\ref{t.cartesian}, the measure $\nu$ is the law of the average of $D$ independent random variables, which are centered and take values in $[-1,1]$. All but a small fraction of the eigenvalues of $K$ are therefore smaller than a multiple of $\sqrt{\log D/D}$ in absolute value. The logarithmic factor appears because, for our choice of parameters, the constant $5/(2\kappa\de^2)$ is of the order of~$D^{3/2}$, and it has to be compensated by the Gaussian tail of the measure $\nu$.

\medskip

\noindent \textbf{Related works.} As mentioned above, the convergence of the free energy of the Edwards--Anderson model to that of the Sherrington--Kirkpatrick model in the limit of large dimension was recently obtained in \cite{aronow2026parisi}. More precisely, it is shown there that, at every temperature and in every uniform external field, the difference between the free energy of the Edwards--Anderson model on the torus $G_L^D$ and that of the Sherrington--Kirkpatrick model tends to zero as $D$ tends to infinity, uniformly over $L \ge 3$. The ground-state energies are also shown to converge. These results allow for an external field, which our method does not cover, but they do not come with a rate of convergence. To obtain the inequality $F_G(\be) \ge F_\SK(\be) - o(1)$ in the presence of an external field, the proof in~\cite{aronow2026parisi} adapts the method introduced in \cite{mourrat2021nonconvex, mourrat2023free} to obtain such bounds for mean-field models with non-convex interactions, and also relies on the synchronization mechanism of \cite{panchenko2015free}. The converse inequality is obtained through the analysis of a message-passing algorithm. 

Earlier rigorous results relating short-range spin glasses to the Sherrington--Kirkpatrick model concern the high-temperature regime, models with spread-out interactions of Kac type, or models on random graphs. At high temperature, an asymptotic expression for the free energy of a general class of models with a sparse variance profile is obtained in~\cite{hachem2026sk}. This covers the Edwards--Anderson model on every sequence of regular graphs whose degree tends to infinity, possibly with a uniform external field, provided that $\be^2 < \log 2$; the limit is then the replica-symmetric free energy of the Sherrington--Kirkpatrick model. For models of Kac type, the dimension is fixed, and the range of the interactions is sent to infinity after the thermodynamic limit. The convergence of the free energy of such models to that of the Sherrington--Kirkpatrick model was obtained in \cite{bovier1998kac, franz2004finite, franz2004kac, frohlich1987comments, guerra2003comments}, under the assumption that the interaction potential is positive semidefinite, in the sense that its Fourier transform is nonnegative. Finally, analogous connections with the Sherrington--Kirkpatrick model have been established for models on sparse random graphs in the limit of large degree. For the Viana--Bray model, a spin glass on a sparse Erd\H{o}s--R\'enyi random graph, the convergence of the free energy in this large-degree limit is shown in~\cite{guerra2004high}. The ground-state energy of the Sherrington--Kirkpatrick model also governs the first correction to the leading-order sizes of maximum cuts and minimum and maximum bisections of Erd\H{o}s--R\'enyi and random regular graphs \cite{dembo2017extremal}; see also \cite{jagannath2018max, sen2018optimization} for related results on other cut and hypergraph optimization problems.

We also mention that Theorem~\ref{t.general} applies to some mean-field models. For instance, if $G$ is the complete bipartite graph with $n$ vertices on each side, then the Edwards--Anderson model on $G$ is the bipartite Sherrington--Kirkpatrick model with two species of equal sizes, which is a basic example of a multi-species model with a non-convex covariance function. In the absence of an external field, the limit free energy of this model coincides with that of the Sherrington--Kirkpatrick model; see \cite[Corollary~9.4 and Remark~9.5]{chen2026free} and the references therein. In this case, Theorem~\ref{t.general} states that $|F_G(\be) - F_{\SK,2n}(\be)| \le (\frac 3 2 + 4 \be^2) \, n^{-1/5}$.

\medskip

\noindent \textbf{Organization of the paper.} In Section~\ref{s.branch}, we present the enriched free energy and those of its properties that we need, for an arbitrary Gaussian Hamiltonian with constant variance. Section~\ref{s.concentration} is devoted to the proof of the matrix inequality \eqref{e.matrix.ineq}, which is valid for every such Hamiltonian that is invariant under spin flips. In Section~\ref{s.interpolation}, we introduce the interpolation between the two models, bound the difference between the two free energies in terms of the derivative of the enriched free energy along the interpolation, and express this derivative in terms of the matrix $V$. Theorems~\ref{t.torus}, \ref{t.general} and~\ref{t.cartesian} are proved in Section~\ref{s.spectral}. Finally, Section~\ref{s.complements} contains the extension to non-Gaussian couplings and the proof of the lower bound \eqref{e.intro.lower}.

\medskip

\noindent \textbf{Notation.} We write $|w|$ for the Euclidean norm of a vector $w$, and $\|w\|_1 := \sum_i |w_i|$. For two vectors $w$ and $w'$ of the same dimension, we write $w \cdot w'$ for their scalar product, and $w \circ w' := (w_i w'_i)_i$ for their entrywise product. We also write $A \circ B$ for the entrywise product of two matrices of the same size, and recall that, by the Schur product theorem, the entrywise product of two positive semidefinite matrices is positive semidefinite. For symmetric matrices $A$ and $B$, we write $A \preceq B$ to mean that $B - A$ is positive semidefinite. We denote by $\|A\|_\op$ the operator norm of the matrix $A$, by $A^{\msf T}$ its transpose, by $\Id$ the identity matrix, and by $\diag(w)$ the diagonal matrix whose diagonal entries are the coordinates of the vector $w$. For a graph $G = (\mcl V, \mcl E)$ as above, we identify $\R^{\mcl V}$ with $\R^N$, we write $(e_i)_{i \in \mcl V}$ for its canonical basis, and for every $S \subseteq \mcl V$, we set $\1_S := \sum_{i \in S} e_i$ and $\1 := \1_{\mcl V}$. For an interval $I \subseteq [0,1]$, we also write $\1_I$ for the indicator function of $I$. We denote by~$K$ the adjacency matrix of $G$ divided by $z$, and we set $\Pi := N^{-1} \, \1 \1^{\msf T}$. The matrix $K$ is symmetric, and it satisfies $K \1 = \1$ and $\|K\|_\op \le 1$, while $\Pi$ is the orthogonal projection onto the constant vectors. In particular, we have $K \Pi = \Pi K = \Pi$.

\medskip

\noindent \textbf{Contributions and statement on AI use.} Initial results were obtained by EM and GP, with assistance from Claude Fable 5.1 and 5.2 and GPT-6 Astra. Building on their preliminary draft, JCM rewrote and strengthened some results, with assistance from Claude Fable 5.2 and GPT-6 Astra, and manually verified all statements and proofs and polished the paper.

\medskip

\noindent\textbf{Lean formalization.} A formalization of our results in Lean is available at {\small \url{https://doi.org/10.5281/zenodo.25575328}}. This formalization was generated by GPT-6.3 Astra. 

\medskip

\noindent \textbf{Acknowledgements.} EM has been supported by funding from the 2021 first FIS (Fondo Italiano per la Scienza) funding scheme (FIS783 - SMaC - Statistical Mechanics and Complexity) from Italian MUR (Ministry of University and Research). JCM acknowledges the support of the MSCA grant SLOHD (101203974).

%
%
%
%
\section{The branch and the enriched free energy}\label{s.branch}

In this section, we present the construction of the enriched free energy of \cite{boursier2026free} and the properties of this object that we will need. The results of \cite{boursier2026free} are stated for Hamiltonians whose covariance is a function of the overlap, and this is not the case for the Edwards--Anderson model. However, the arguments only use that the Hamiltonian is a Gaussian field with constant variance. We therefore work in this generality, and we provide proofs, except for the basic properties of the partial differential equation that underlies the construction (well-posedness, comparison principle, and smooth dependence on parameters), which we quote from \cite{boursier2026free} and collect in Proposition~\ref{p.pde} below. The setting is otherwise simpler than that of \cite{boursier2026free}: there is a single species of spins, the magnetization is not constrained, and the path that parametrizes the auxiliary field is affine.

\subsection{Setting}
Throughout this section, $\mcl V$ is a finite set with $N \ge 1$ elements, and $\Sigma_N := \{-1,1\}^{\mcl V}$, which we view as a subset of $\R^{\mcl V} \simeq \R^N$. We fix an integer $d \ge 1$, a family $(v_\si)_{\si \in \Sigma_N}$ of vectors of $\R^d$, and a constant $c \ge 0$ such that $|v_\si|^2 = c$ for every $\si \in \Sigma_N$. We let $g$ be a standard Gaussian vector in $\R^d$, and we consider the Hamiltonian
\begin{equation}\label{e.def.gaussian}
 H(\si) := g \cdot v_\si, \qquad \si \in \Sigma_N.
\end{equation}
This is a centered Gaussian field with covariance $\E[H(\si) H(\tau)] = v_\si \cdot v_\tau$, and in particular, the variance of $H(\si)$ is equal to $c$ for every $\si \in \Sigma_N$. The inverse temperature is included in the vectors $v_\si$. We will see in Section~\ref{s.interpolation} that the Hamiltonians of interest to us are of this form. The free energy of $H$ is
\begin{equation}\label{e.def.free.energy}
 F(H;0) := -\frac 1 N \, \E \log \sum_{\si \in \Sigma_N} \exp \bigl( H(\si) \bigr),
\end{equation}
and our aim is to define an enriched version $F(H;\kappa)$ of this quantity, for every $\kappa > 0$.

\subsection{The branch equation}\label{s.branch.equation}
We fix $\kappa > 0$. For every $g \in \R^d$, we consider the backward equation
\begin{equation}\label{e.branch.pde}
 \dr_r U + \kappa \Delta U + \kappa r \, |\nabla U|^2 = 0 \quad \text{on } [0,1) \times \R^N,
\end{equation}
with the terminal condition
\begin{equation}\label{e.def.terminal}
 U(1,x;g) := \log \sum_{\si \in \Sigma_N} \exp \bigl( g \cdot v_\si + x \cdot \si \bigr), \qquad x \in \R^N.
\end{equation}
Here and throughout, the gradient $\nabla$, the Hessian $\nabla^2$ and the Laplacian $\Delta$ are taken with respect to the variable $x \in \R^N$, unless a subscript indicates otherwise. In the terminology of \cite{boursier2026free}, the equation \eqref{e.branch.pde} is the branch equation for a single species of spins and for the path $q(r) := \kappa(1+r)$. The function $U(1,\cdot\,;g)$ is smooth. Its gradient is the mean of~$\si$ under the Gibbs measure on $\Sigma_N$ with Hamiltonian $\si \mapsto g \cdot v_\si + x \cdot \si$, and thus takes values in $[-1,1]^N$. Its Hessian is the covariance matrix of $\si$ under this measure, and all its derivatives of positive order are bounded, since they are cumulants of the bounded vector~$\si$. Since $\si_i^2 = 1$ for every $i \in \mcl V$, the trace of this covariance matrix is equal to $N$ minus the squared norm of the mean of $\si$, and we thus have
\begin{equation}\label{e.terminal.laplacian}
 \Delta U(1,x;g) = N - |\nabla U(1,x;g)|^2 \in [0,N].
\end{equation}

We say that a function $\psi : \R^N \to \R$ is an \emph{admissible terminal condition} if it is smooth, its derivatives of all positive orders are bounded, and its first derivatives take values in $[-1,1]$. By the previous paragraph, the function $U(1,\cdot\,;g)$ is an admissible terminal condition. The next proposition collects the properties of the equation \eqref{e.branch.pde} that we will use.

\begin{proposition}[Properties of the branch equation \cite{boursier2026free}]\label{p.pde}
The following statements hold.
\begin{enumerate}
\item \emph{Well-posedness.} For every admissible terminal condition $\psi$, there exists a unique continuous function $U$ on $[0,1] \times \R^N$ with bounded spatial gradient that is a classical solution of \eqref{e.branch.pde} and satisfies $U(1,\cdot) = \psi$. Moreover, we have $|\dr_{x_i} U| \le 1$ for every $i \in \mcl V$, the spatial derivatives of $U$ of all positive orders are bounded and continuous on $[0,1] \times \R^N$, and $\dr_r U$ is bounded and continuous.
\item \emph{Comparison principle.} Let $\tilde U_1$ and $\tilde U_2$ be two continuous functions on $[0,1] \times \R^N$ with bounded spatial gradients, and suppose that, for each $k \in \{1,2\}$, the function $\tilde U_k$ is a classical solution of
\begin{equation*}  
 \dr_r \tilde U_k + \kappa \Delta \tilde U_k + \kappa r \, |\nabla \tilde U_k|^2 = \phi_k \quad \text{on } [0,1) \times \R^N,
\end{equation*}
for some bounded and continuous function $\phi_k$. If $\phi_1 \le \phi_2$ and $\tilde U_1(1,\cdot) \ge \tilde U_2(1,\cdot)$, then $\tilde U_1 \ge \tilde U_2$ on $[0,1] \times \R^N$.
\item \emph{Dependence on a parameter.} Let $(\psi^y)_{y \in \R}$ be a family of admissible terminal conditions such that the mapping $(x,y) \mapsto \psi^y(x)$ is smooth, with bounded derivatives of all positive orders, and for every $y \in \R$, let $U^y$ denote the solution of \eqref{e.branch.pde} with the terminal condition $\psi^y$. Then for every $r \in [0,1]$, the mapping $(x,y) \mapsto U^y(r,x)$ is smooth. Its derivatives of all positive orders are continuous in $(r,x,y)$, and bounded uniformly over $(r,x)$ and locally uniformly over $y$. Moreover, each derivative of $U^y$ with respect to $y$ is a classical solution of the linear parabolic equation obtained by differentiating \eqref{e.branch.pde}.
\item \emph{Dependence on the disorder.} For every $g \in \R^d$, let $U(\cdot,\cdot\,;g)$ denote the solution of \eqref{e.branch.pde} with the terminal condition \eqref{e.def.terminal}. For every $r \in [0,1]$, the mapping $(x,g) \mapsto U(r,x;g)$ is smooth, and its derivatives of all positive orders are bounded and continuous in $(r,x,g)$.
\end{enumerate}
\end{proposition}

Part~(1) of Proposition~\ref{p.pde} is \cite[Lemma~2.1 and Remark~2.2]{boursier2026free}, part~(2) is contained in \cite[Lemma~2.3]{boursier2026free}, part~(3) is discussed below \cite[Lemma~2.3]{boursier2026free}, and part~(4) is contained in \cite[Lemma~5.3]{boursier2026free}. From now on, for every $g \in \R^d$, we denote by $U(\cdot,\cdot\,;g)$ the solution of \eqref{e.branch.pde} with the terminal condition \eqref{e.def.terminal}, as in part~(4), and when we need to display the dependence of $U$ on $\kappa$, we write $U_\kappa$ in place of $U$. The linear equations appearing in part~(3) involve the operator
\begin{equation}\label{e.def.generator}
 \mcl A := \dr_r + \kappa \Delta + 2 \kappa r \, \nabla U \cdot \nabla,
\end{equation}
which is the backward generator of the diffusion process introduced in the next subsection.

\subsection{The branch and the Gibbs measures at level \texorpdfstring{$r$}{r}}
Let $X_0$ be a centered Gaussian vector in $\R^N$ with covariance matrix $2\kappa \, \Id$, and let $W$ be a standard $N$-dimensional Brownian motion, with $g$, $X_0$ and $W$ independent. Since $\nabla U$ and $\nabla^2 U$ are bounded, the stochastic differential equation
\begin{equation}\label{e.branch.sde}
 \d X_r = 2 \kappa r \, \nabla U(r,X_r;g) \, \d r + \sqrt{2\kappa} \, \d W_r, \qquad 0 \le r \le 1,
\end{equation}
started from $X_0$, has a unique strong solution. Following \cite{boursier2026free}, we call the process $X$ the \emph{branch}. After sampling $g$ and $X$, we sample one configuration $\si \in \Sigma_N$ according to the Gibbs measure with Hamiltonian $\tau \mapsto H(\tau) + X_1 \cdot \tau$, that is,
\begin{equation}\label{e.sampled.configuration}
 \P \bigl( \si = \tau \bigm| g, X \bigr) = \exp \bigl( g \cdot v_\tau + X_1 \cdot \tau - U(1,X_1;g) \bigr), \qquad \tau \in \Sigma_N.
\end{equation}
We call $\si$ the \emph{sampled configuration}. Throughout the paper, $\E$ denotes the expectation with respect to all sources of randomness, namely the disorder $g$, the initial value $X_0$, the Brownian motion $W$, and the sampled configuration $\si$.

For every $r \in [0,1]$, let $\mcl G_r$ be the $\sigma$-algebra generated by $g$, $X_0$ and $(W_t)_{t \le r}$. It does not contain the sampled configuration, even for $r = 1$. For a function $f$ of $n$ configurations $\si^1, \ldots, \si^n$, we write $\langle f \rangle_r$ for the integral of $f$ against the $n$-fold product of the conditional law of $\si$ given $\mcl G_r$. In other words, under $\langle \cdot \rangle_r$, the replicas $\si^1, \ldots, \si^n$ are conditionally independent given $\mcl G_r$, and each of them has the conditional law of $\si$ given $\mcl G_r$. We call $\langle \cdot \rangle_r$ the Gibbs measure at level~$r$. When $n = 1$, we have $\langle f \rangle_r = \E[f(\si) \mid \mcl G_r]$, so that $r \mapsto \langle f \rangle_r$ is a martingale. At $r = 1$, the measure $\langle \cdot \rangle_1$ is the Gibbs measure appearing in \eqref{e.sampled.configuration}. For $r < 1$, the measure $\langle \cdot \rangle_r$ integrates over the continuation of the branch after level~$r$: to sample two replicas at level $r$, one uses two independent continuations of the branch after level $r$, each followed by an independent draw from the Gibbs measure \eqref{e.sampled.configuration} in its terminal field. For a function $f$ of one configuration, we write
\begin{equation*}  
 \Var_r(f) := \langle f^2 \rangle_r - \langle f \rangle_r^2
\end{equation*}
for its conditional variance given $\mcl G_r$. We also set
\begin{equation}\label{e.def.posterior}
 \msf m_r := \langle \si \rangle_r, \qquad
 \msf C_r := \bigl\langle (\si - \msf m_r)(\si - \msf m_r)^{\msf T} \bigr\rangle_r, \qquad
 \msf B_r := \nabla^2 U(r,X_r;g).
\end{equation}
Thus $\msf m_r \in [-1,1]^N$ and $\msf C_r$ are the conditional mean and the conditional covariance matrix of the sampled configuration given $\mcl G_r$. We call $\msf B_r$ the response matrix. Since $\si_i^2 = 1$ for every $i \in \mcl V$, we have
\begin{equation}\label{e.trace.covariance}
 \msf C_{r,ii} = 1 - \msf m_{r,i}^2 \quad \text{ and } \quad \tr \msf C_r = N - |\msf m_r|^2.
\end{equation}
For every $i \in \mcl V$ and $r \in [0,1]$, we also set
\begin{equation}\label{e.def.p}
 p_i(r) := \E \bigl[ \msf m_{r,i}^2 \bigr] \in [0,1]
 \quad \text{ and } \quad
 p(r) := \frac 1 N \sum_{i \in \mcl V} p_i(r) = \frac 1 N \, \E |\msf m_r|^2.
\end{equation}
Since two replicas $\si^1$ and $\si^2$ at level $r$ are conditionally independent given $\mcl G_r$, with conditional mean $\msf m_r$, we have $\E \langle \si^1_i \si^2_i \rangle_r = p_i(r)$. In other words, the quantity $p_i(r)$ is the mean overlap between two replicas at the site $i$ and at level $r$. Since $r \mapsto \msf m_{r,i}$ is a martingale, we also have, for every $t \le r$,
\begin{equation}\label{e.p.increment}
 \E \bigl[ (\msf m_{r,i} - \msf m_{t,i})^2 \bigr] = p_i(r) - p_i(t),
\end{equation}
and in particular, the function $p_i$ is nondecreasing.

\subsection{The response identity}
For a function $f : \Sigma_N \to \R$ and $y \in \R$, let $U^y$ denote the solution of \eqref{e.branch.pde} with the terminal condition obtained from \eqref{e.def.terminal} by adding $y f(\si)$ to the Hamiltonian, that is,
\begin{equation*}  
 U^y(1,x;g) := \log \sum_{\si \in \Sigma_N} \exp \bigl( g \cdot v_\si + x \cdot \si + y f(\si) \bigr),
\end{equation*}
so that $U^0 = U$. The derivatives of positive order of the mapping $(x,y) \mapsto U^y(1,x;g)$ are cumulants of bounded random variables, so this family of terminal conditions satisfies the assumptions of part~(3) of Proposition~\ref{p.pde}. The function $U^y$ therefore depends smoothly on $y$, and we define the response to the observable $f$ at level $r$ by
\begin{equation}\label{e.def.response}
 \Xi_r(f) := \dr_y^2 U^y(r,X_r;g) \big|_{y = 0}.
\end{equation}
The next lemma is \cite[Lemma~3.1]{boursier2026free} in our setting. It identifies the first two derivatives of~$U^y$ along the branch in terms of the Gibbs measures.

\begin{lemma}[Gibbs averages and response along the branch]\label{l.response}
Let $f : \Sigma_N \to \R$. For every $r \in [0,1]$, we have
\begin{align}
 \dr_y U^y(r,X_r;g) \big|_{y=0} & = \langle f \rangle_r,
 \label{e.response.first} \\
 \Xi_r(f) & = r \Var_r(f) + \int_r^1 \E \bigl[ \Var_t(f) \bigm| \mcl G_r \bigr] \, \d t.
 \label{e.response.second}
\end{align}
In particular, we have $\msf m_r = \nabla U(r,X_r;g)$, and the response matrix satisfies
\begin{equation}\label{e.response.matrix}
 \msf B_r = r \msf C_r + \int_r^1 \E \bigl[ \msf C_t \bigm| \mcl G_r \bigr] \, \d t
 \quad \text{ and } \quad
 r \msf C_r \preceq \msf B_r \preceq \msf C_r.
\end{equation}
Moreover,
\begin{equation}\label{e.mean.martingale}
 \d \msf m_r = \sqrt{2\kappa} \, \msf B_r \, \d W_r.
\end{equation}
\end{lemma}

\begin{proof}
The proof is a direct adaptation of that of \cite[Lemma~3.1]{boursier2026free}, and we provide it for the reader's convenience.
Let $U' := \dr_y U^y \big|_{y=0}$ and $U'' := \dr_y^2 U^y \big|_{y=0}$. By part~(3) of Proposition~\ref{p.pde}, these functions have bounded spatial gradients, and differentiating \eqref{e.branch.pde} once and twice in $y$ at $y = 0$, we find that
\begin{equation}\label{e.linearized}
 \mcl A U' = 0 \quad \text{ and } \quad \mcl A U'' = - 2 \kappa r \, |\nabla U'|^2,
\end{equation}
where $\mcl A$ is the operator defined in \eqref{e.def.generator}. The terminal values $U'(1,x)$ and $U''(1,x)$ are the mean and the variance of $f$ under the Gibbs measure with Hamiltonian $\si \mapsto g \cdot v_\si + x \cdot \si$, so that $U'(1,X_1) = \langle f \rangle_1$ and $U''(1,X_1) = \Var_1(f)$, by \eqref{e.sampled.configuration}.

By It\^o's formula and the first identity in \eqref{e.linearized}, the process $r \mapsto U'(r,X_r)$ is a continuous martingale with terminal value $\langle f \rangle_1 = \E[f(\si) \mid \mcl G_1]$. Hence $U'(r,X_r) = \E[f(\si) \mid \mcl G_r] = \langle f \rangle_r$, which is \eqref{e.response.first}. In particular, the martingale $r \mapsto \langle f \rangle_r$ is bounded and continuous, and its quadratic variation, which we denote by $r \mapsto [f]_r$, satisfies $\d [f]_r = 2\kappa \, |\nabla U'(r,X_r)|^2 \, \d r$. We now observe that the two processes
\begin{equation}\label{e.two.martingales}
 r \mapsto \Xi_r(f) + \int_0^r t \, \d [f]_t \quad \text{ and } \quad r \mapsto \Var_r(f) + [f]_r
\end{equation}
are martingales. For the first one, this follows from It\^o's formula applied to $U''(r,X_r)$ and the second identity in \eqref{e.linearized}. For the second one, we write
\begin{equation*}  
 \Var_r(f) + [f]_r = \langle f^2 \rangle_r - \bigl( \langle f \rangle_r^2 - [f]_r \bigr),
\end{equation*}
and both terms on the right-hand side are martingales. Since $\Xi_1(f) = U''(1,X_1) = \Var_1(f)$, the martingale property of the first process in \eqref{e.two.martingales} gives
\begin{equation*}  
 \Xi_r(f) = \E \Ll[ \Var_1(f) + \int_r^1 t \, \d [f]_t \Bigm| \mcl G_r \Rr].
\end{equation*}
An integration by parts yields
\begin{equation*}  
 \int_r^1 t \, \d [f]_t = r \bigl( [f]_1 - [f]_r \bigr) + \int_r^1 \bigl( [f]_1 - [f]_t \bigr) \, \d t,
\end{equation*}
and by the martingale property of the second process in \eqref{e.two.martingales}, we have, for every $t \in [r,1]$,
\begin{equation*}  
 \E \bigl[ [f]_1 - [f]_t \bigm| \mcl G_r \bigr] = \E \bigl[ \Var_t(f) - \Var_1(f) \bigm| \mcl G_r \bigr].
\end{equation*}
Combining the last three displays, we obtain \eqref{e.response.second}.

We now fix $w \in \R^N$, and apply these identities to the observable $f(\si) := w \cdot \si$. In this case, we have $U^y(1,x;g) = U(1,x + y w;g)$. Since the equation \eqref{e.branch.pde} is invariant under translations of the variable $x$, the uniqueness of solutions implies that $U^y(r,x;g) = U(r,x+yw;g)$ for every $r \in [0,1]$, and therefore $U' = w \cdot \nabla U$ and $U'' = w \cdot \nabla^2 U w$. The identity \eqref{e.response.first} thus becomes $w \cdot \nabla U(r,X_r;g) = w \cdot \msf m_r$, and \eqref{e.response.second} becomes
\begin{equation*}  
 w \cdot \msf B_r w = r \, w \cdot \msf C_r w + \int_r^1 \E \bigl[ w \cdot \msf C_t w \bigm| \mcl G_r \bigr] \, \d t.
\end{equation*}
Since $w$ is arbitrary and the matrices involved are symmetric, this proves that $\msf m_r = \nabla U(r,X_r;g)$ and the first part of \eqref{e.response.matrix}. The inequality $r \msf C_r \preceq \msf B_r$ follows, since $\msf C_t \succeq 0$. For the inequality $\msf B_r \preceq \msf C_r$, we use the decomposition of the conditional covariance of~$\si$, which gives, for every $t \in [r,1]$,
\begin{equation*}  
 \msf C_r = \E \bigl[ \msf C_t \bigm| \mcl G_r \bigr] + \E \bigl[ (\msf m_t - \msf m_r)(\msf m_t - \msf m_r)^{\msf T} \bigm| \mcl G_r \bigr] \succeq \E \bigl[ \msf C_t \bigm| \mcl G_r \bigr].
\end{equation*}
Finally, differentiating \eqref{e.branch.pde} with respect to $x_i$ shows that $\mcl A (\dr_{x_i} U) = 0$ for every $i \in \mcl V$, and It\^o's formula then yields \eqref{e.mean.martingale}.
\end{proof}

The law of $g$ plays no role in the statement and the proof of Lemma~\ref{l.response}, which remain valid if $g$ is an arbitrary random vector independent of $(X_0,W)$, or a deterministic vector. Similarly, the branch can be started from an arbitrary point: for every $r_0 \in [0,1]$ and $x_0 \in \R^N$, we can consider the solution of \eqref{e.branch.sde} on $[r_0,1]$ started from $x_0$ at level $r_0$, sample a configuration as in \eqref{e.sampled.configuration}, and define the associated Gibbs measures at level $r \in [r_0,1]$. Lemma~\ref{l.response} and its proof apply verbatim to this situation. We use this observation to show that the function $U$ is convex and Lipschitz continuous, jointly in the field and in the disorder.

\begin{lemma}[Convexity and growth of $U$]\label{l.U.bounds}
For every $r \in [0,1]$, $x, \hat x \in \R^N$ and $g, \hat g \in \R^d$, we have
\begin{gather}
 \bigl| (\hat x, \hat g) \cdot \nabla_{(x,g)} U(r,x;g) \bigr|^2 \le (N+c) \bigl( |\hat x|^2 + |\hat g|^2 \bigr),
 \label{e.joint.convexity} \\
 0 \le (\hat x, \hat g) \cdot \nabla_{(x,g)}^2 U(r,x;g) \, (\hat x, \hat g) \le (N+c) \bigl( |\hat x|^2 + |\hat g|^2 \bigr),
 \label{e.joint.hessian} \\
 |U(r,x;g)| \le \sup_{t \in [0,1]} |U(t,0;0)| + \sqrt{N+c} \, \bigl( |x| + |g| \bigr).
 \label{e.linear.growth}
\end{gather}
In particular, we have $0 \preceq \nabla^2 U(r,x;g) \preceq (N+c) \, \Id$.
\end{lemma}

\begin{proof}
We consider the observable $f(\si) := \hat x \cdot \si + \hat g \cdot v_\si$, and the associated functions $U^y$ defined at the beginning of this subsection. For every $y \in \R$, we have $U(1,x + y \hat x; g + y \hat g) = U^y(1,x;g)$, and thus, by the invariance of \eqref{e.branch.pde} under translations of the variable $x$ and the uniqueness of solutions, $U(r,x + y \hat x; g + y \hat g) = U^y(r,x;g)$ for every $r \in [0,1]$. The first and second derivatives in $y$ of this quantity at $y = 0$ are the quantities appearing between absolute values in \eqref{e.joint.convexity} and in the middle of~\eqref{e.joint.hessian}, respectively. By Lemma~\ref{l.response} applied to the branch started from $x$ at level $r$, the former is an average of $f$, while the latter is a combination of conditional variances of $f$ with nonnegative weights whose sum is one. The bounds \eqref{e.joint.convexity} and \eqref{e.joint.hessian} thus follow from the fact that, by the Cauchy--Schwarz inequality, $f(\si)^2 \le (|\hat x|^2 + |\hat g|^2)(N + c)$ for every $\si \in \Sigma_N$. The bound \eqref{e.linear.growth} follows from \eqref{e.joint.convexity} and the continuity of $r \mapsto U(r,0;0)$, and the last part of the statement is \eqref{e.joint.hessian} with $\hat g = 0$.
\end{proof}

\subsection{The enriched free energy}
For every $\kappa > 0$, we define the enriched free energy of the Hamiltonian $H$ by
\begin{equation}\label{e.def.enriched}
 F(H;\kappa) := 2 \kappa - \frac 1 N \, \E \, U_\kappa(0,X_0;g),
\end{equation}
where we recall that $U = U_\kappa$ denotes the solution of \eqref{e.branch.pde} with the terminal condition \eqref{e.def.terminal}, and that we only display the subscript $\kappa$ when we want to emphasize the dependence on this parameter. Up to an additive constant that does not depend on $\kappa$, this is the enriched free energy of \cite[Definition~2.4]{boursier2026free}, in the form given by \cite[Lemma~2.5]{boursier2026free}, evaluated at the path $q(r) = \kappa(1+r)$. Since $\dr_r U + \kappa \Delta U + 2 \kappa r \, |\nabla U|^2 = \kappa r \, |\nabla U|^2$, by \eqref{e.branch.pde}, It\^o's formula and Lemma~\ref{l.response} give that
\begin{equation*}  
 \E \, U(0,X_0;g) = \E \Ll[ U(1,X_1;g) - \kappa \int_0^1 r \, |\msf m_r|^2 \, \d r \Rr],
\end{equation*}
and by \eqref{e.def.terminal}, the quantity $U(1,X_1;g)$ is the logarithm of the partition function associated with the Hamiltonian $\si \mapsto H(\si) + X_1 \cdot \si$. In this sense, $F(H;\kappa)$ is the free energy of a system in which the spins are coupled to the auxiliary random field $X_1$, up to correction terms. The next lemma shows that this coupling has a small effect on the free energy when $\kappa$ is small. Its proof is a variant of that of \cite[Lemma~4.3]{boursier2026free}. In the setting of \cite{boursier2026free}, a formula for the derivative of the enriched free energy with respect to $\kappa$ is given in \cite[Theorem~4.1]{boursier2026free}, but we will not need it here.

\begin{lemma}[Cost of the auxiliary field]\label{l.field.cost}
For every $\kappa > 0$, we have
\begin{equation}\label{e.field.cost}
 0 \le F(H;\kappa) - F(H;0) \le \frac 3 2 \kappa.
\end{equation}
\end{lemma}

\begin{proof}
We decompose the proof into two steps.

\emph{Step 1.} We show that, for every $x \in \R^N$ and $g \in \R^d$,
\begin{equation}\label{e.barriers}
 \frac{\kappa N}{2} \le U(0,x;g) - U(1,x;g) \le \kappa N.
\end{equation}
We fix $g \in \R^d$, and we write $\psi := U(1,\cdot\,;g)$ for the terminal condition \eqref{e.def.terminal}. We recall that $\nabla \psi$ takes values in $[-1,1]^N$, so that $|\nabla \psi|^2 \le N$, and that $\Delta \psi = N - |\nabla \psi|^2$, by \eqref{e.terminal.laplacian}. For every $(r,x) \in [0,1] \times \R^N$, we set
\begin{equation*}  
 \tilde U_-(r,x) := \psi(x) + \frac{\kappa N}{2} \, (1-r^2)
 \quad \text{ and } \quad
 \tilde U_+(r,x) := \psi(x) + \kappa N \, (1-r).
\end{equation*}
These two functions are continuous, they have bounded spatial gradients, and they coincide with $\psi$ at $r = 1$. Moreover, a direct computation gives
\begin{align*}
 \dr_r \tilde U_- + \kappa \Delta \tilde U_- + \kappa r \, |\nabla \tilde U_-|^2 & = \kappa (1-r) \bigl( N - |\nabla \psi|^2 \bigr) \ge 0, \\
 \dr_r \tilde U_+ + \kappa \Delta \tilde U_+ + \kappa r \, |\nabla \tilde U_+|^2 & = - \kappa (1-r) \, |\nabla \psi|^2 \le 0,
\end{align*}
and the right-hand sides of these two identities are bounded and continuous functions of $(r,x)$. Since the function $U(\cdot,\cdot\,;g)$ is a classical solution of \eqref{e.branch.pde} with the same terminal condition $\psi$, two applications of the comparison principle in part~(2) of Proposition~\ref{p.pde} yield that
\begin{equation*}  
 \tilde U_- \le U(\cdot,\cdot\,;g) \le \tilde U_+ \quad \text{on } [0,1] \times \R^N.
\end{equation*}
Evaluating these inequalities at $r = 0$, we obtain \eqref{e.barriers}.

\emph{Step 2.} We show that
\begin{equation}\label{e.heat}
 0 \le \E \, U(1,X_0;g) - \E \, U(1,0;g) \le \kappa N.
\end{equation}
Let $\xi$ be a standard Gaussian vector in $\R^N$ independent of $g$, so that $X_0$ has the same law as $\sqrt{2\kappa} \, \xi$. Since the first two derivatives of the function $U(1,\cdot\,;g)$ are bounded, a Gaussian integration by parts gives, for every $t > 0$,
\begin{equation*}  
 \frac{\d}{\d t} \, \E \, U \bigl( 1, \sqrt{2t} \, \xi; g \bigr) = \frac{1}{\sqrt{2t}} \, \E \bigl[ \xi \cdot \nabla U \bigl( 1,\sqrt{2t} \, \xi; g \bigr) \bigr] = \E \bigl[ \Delta U \bigl( 1,\sqrt{2t} \, \xi; g \bigr) \bigr],
\end{equation*}
and by \eqref{e.terminal.laplacian}, this quantity belongs to $[0,N]$. Since the function $t \mapsto \E \, U(1,\sqrt{2t} \, \xi;g)$ is continuous on $[0,\kappa]$, we obtain \eqref{e.heat} by integrating over $t \in (0,\kappa)$.

\emph{Conclusion.} Combining \eqref{e.barriers}, evaluated at $x = X_0$, with \eqref{e.heat}, we get
\begin{equation*}  
 \frac{\kappa N}{2} \le \E \, U(0,X_0;g) - \E \, U(1,0;g) \le 2 \kappa N.
\end{equation*}
By \eqref{e.def.free.energy} and \eqref{e.def.terminal}, we have $\E \, U(1,0;g) = - N F(H;0)$, and the definition of $F(H;\kappa)$ in \eqref{e.def.enriched} thus gives
\begin{equation*}  
 F(H;\kappa) - F(H;0) = 2 \kappa - \frac 1 N \Ll( \E \, U(0,X_0;g) - \E \, U(1,0;g) \Rr) \in \Ll[ 0, \frac 3 2 \kappa \Rr].
\end{equation*}
This is \eqref{e.field.cost}.
\end{proof}

\subsection{The joint law and its symmetries}
The concentration estimate of Section~\ref{s.concentration} relies on an explicit description of the joint law of the disorder, the branch, and the sampled configuration. Let $Z_r := X_0 + \sqrt{2\kappa} \, W_r$ denote the Gaussian part of the branch, and let $\ga_\kappa$ denote the law of the pair $(g,Z)$, which is a Gaussian probability measure on the product of $\R^d$ and of the space of continuous paths from $[0,1]$ to $\R^N$. The next lemma is \cite[Lemma~5.2]{boursier2026free} in our setting.

\begin{lemma}[Joint density]\label{l.density}
The law of $(g,X,\si)$ has density
\begin{equation}\label{e.joint.density}
 \exp \Ll( g \cdot v_\si + x_1 \cdot \si - \int_0^1 U(r,x_r;g) \, \d r \Rr)
\end{equation}
at $(g,x,\si)$ with respect to the product of $\ga_\kappa$ and the counting measure on $\Sigma_N$.
\end{lemma}

\begin{proof}
We argue conditionally on $g$. Let $x = (x_r)_{r \in [0,1]}$ denote the canonical process on the space of continuous paths, and let $\tilde W_r := (2\kappa)^{-1/2} (x_r - x_0)$, which under the law of $Z$ is a standard Brownian motion independent of $x_0$. Since $|\nabla U| \le \sqrt N$, Girsanov's theorem and the uniqueness in law of the solution of \eqref{e.branch.sde} imply that the law of $X$ has a density with respect to the law of $Z$, which is given by
\begin{equation*}  
 \exp \Ll( \sqrt{2\kappa} \int_0^1 r \, \nabla U(r,x_r;g) \cdot \d \tilde W_r - \kappa \int_0^1 r^2 \, |\nabla U(r,x_r;g)|^2 \, \d r \Rr).
\end{equation*}
On the other hand, under the law of $Z$, It\^o's formula and \eqref{e.branch.pde} give
\begin{equation*}  
 \d \bigl[ U(r,x_r;g) \bigr] = - \kappa r \, |\nabla U(r,x_r;g)|^2 \, \d r + \sqrt{2\kappa} \, \nabla U(r,x_r;g) \cdot \d \tilde W_r,
\end{equation*}
so that the exponent in the previous display is equal to
\begin{equation*}  
 \int_0^1 r \, \d \bigl[ U(r,x_r;g) \bigr] = U(1,x_1;g) - \int_0^1 U(r,x_r;g) \, \d r.
\end{equation*}
Multiplying by the conditional probability \eqref{e.sampled.configuration} cancels the term $U(1,x_1;g)$, and we obtain the announced result.
\end{proof}

We next record the effect of a symmetry of the Hamiltonian. The following lemma is the counterpart in our setting of \cite[Lemma~2.7]{boursier2026free} and of the discussion at the end of \cite[Section~5.3]{boursier2026free}. For a path $x = (x_r)_{r \in [0,1]}$ and a matrix $T$, we write $T x := (T x_r)_{r \in [0,1]}$.

\begin{lemma}[Symmetries]\label{l.symmetries}
Let $T$ be an orthogonal matrix of size $N$ such that $T \Sigma_N = \Sigma_N$, and let~$O$ be an orthogonal matrix of size $d$ such that $O v_\si = v_{T \si}$ for every $\si \in \Sigma_N$. For every $r \in [0,1]$, $x \in \R^N$ and $g \in \R^d$, we have
\begin{equation}\label{e.symmetry.U}
 U(r,Tx;Og) = U(r,x;g) \quad \text{ and } \quad \nabla U(r,Tx;Og) = T \nabla U(r,x;g).
\end{equation}
Moreover, the law of $(g,X,\si)$ is invariant under the transformation
\begin{equation}\label{e.symmetry.law}
 (g,x,\si) \mapsto (Og, Tx, T\si).
\end{equation}
\end{lemma}

\begin{proof}
We fix $g \in \R^d$ and set $\tilde U(r,x) := U(r,Tx;Og)$. Since $T$ is orthogonal, we have
\begin{equation*}  
 \nabla \tilde U(r,x) = T^{\msf T} \nabla U(r,Tx;Og) \quad \text{ and } \quad \nabla^2 \tilde U(r,x) = T^{\msf T} \nabla^2 U(r,Tx;Og) \, T,
\end{equation*}
so that $|\nabla \tilde U|^2$ and $\Delta \tilde U$ at $(r,x)$ are equal to $|\nabla U|^2$ and $\Delta U$ at $(r,Tx;Og)$, respectively. The function $\tilde U$ is therefore a solution of \eqref{e.branch.pde}, and it is continuous with bounded spatial gradient. Concerning its terminal value, since $O$ and $T$ are orthogonal, we have $Og \cdot v_{T\si} = Og \cdot Ov_\si = g \cdot v_\si$ and $Tx \cdot T\si = x \cdot \si$ for every $\si \in \Sigma_N$. Since $\si \mapsto T\si$ is a bijection of $\Sigma_N$, we obtain
\begin{equation*}  
 \tilde U(1,x) = \log \sum_{\si \in \Sigma_N} \exp \bigl( Og \cdot v_{T\si} + Tx \cdot T\si \bigr) = U(1,x;g).
\end{equation*}
By the uniqueness of solutions, we conclude that $\tilde U = U(\cdot,\cdot\,;g)$. This is the first identity in~\eqref{e.symmetry.U}, and the second one follows by differentiation. We now turn to the second part of the statement. The Gaussian measure $\ga_\kappa$ is invariant under the mapping $(g,x) \mapsto (Og,Tx)$, since $O$ and $T$ are orthogonal, and the counting measure on $\Sigma_N$ is invariant under $\si \mapsto T\si$. The density \eqref{e.joint.density} is also invariant under the transformation \eqref{e.symmetry.law}, by the first identity in~\eqref{e.symmetry.U} and the two identities used in the computation of $\tilde U(1,x)$. The result thus follows from Lemma~\ref{l.density}.
\end{proof}

%
%
%
%
\section{A matrix estimate for overlap fluctuations}\label{s.concentration}

In this section, we consider a Hamiltonian $H$ of the form \eqref{e.def.gaussian} and a parameter $\kappa > 0$, together with the associated objects introduced in Section~\ref{s.branch}. For two replicas $\si^1$ and $\si^2$, we write $u := \si^1 \circ \si^2$ for the vector of their site overlaps. For every $r \in [0,1]$, we denote by $V_r$ the covariance matrix of the vector $u$ under the probability measure $\E \langle \cdot \rangle_r$, that is,
\begin{equation*}  
 V_{r,ij} := \E \langle u_i u_j \rangle_r - \E \langle u_i \rangle_r \, \E \langle u_j \rangle_r, \qquad i,j \in \mcl V.
\end{equation*}
Since $\E \langle u_i u_j \rangle_r = \E [ \langle \si_i \si_j \rangle_r^2 ]$ and $\E \langle u_i \rangle_r = \E[\msf m_{r,i}^2]$, and since the martingales $r \mapsto \langle \si_i \si_j \rangle_r$ and $r \mapsto \msf m_{r,i}$ are bounded and continuous, as observed in the proof of Lemma~\ref{l.response}, the mapping $r \mapsto V_r$ is continuous. We define
\begin{equation}\label{e.def.V}
 V := \int_0^1 V_r \, \d r.
\end{equation}
The matrix $V$ is positive semidefinite, since it is an integral of covariance matrices, and its diagonal entries are at most $1$, since each coordinate of $u$ takes values in $\{-1,1\}$. In other words, we have
\begin{equation}\label{e.V.bounds}
 V \succeq 0, \qquad V_{ii} \le 1 \ \text{ for every } i \in \mcl V, \qquad \tr V \le N.
\end{equation}
For every $w \in \R^N$, the quantity $w \cdot V w$ is the variance of the weighted overlap $w \cdot u = \sum_{i \in \mcl V} w_i \, \si^1_i \si^2_i$ under the measure $\E \langle \cdot \rangle_r$, integrated over the levels $r \in [0,1]$.

The main result of this section is an upper bound on the matrix $V$, which is valid under a symmetry assumption on the Hamiltonian. We say that the Hamiltonian $H$ is \emph{invariant under spin flips} if, for every $\tau \in \Sigma_N$, there exists an orthogonal matrix $O_\tau$ of size $d$ such that $O_\tau v_\si = v_{\tau \circ \si}$ for every $\si \in \Sigma_N$. In this case, the covariance $v_\si \cdot v_{\si'}$ of the Hamiltonian is unchanged if the two configurations $\si$ and $\si'$ are replaced by $\tau \circ \si$ and $\tau \circ \si'$, for any $\tau \in \Sigma_N$. We will see in Section~\ref{s.interpolation} that the Hamiltonians of interest to us have this property.

\begin{proposition}[Matrix inequality for overlap fluctuations]\label{p.concentration}
Assume that the Hamiltonian $H$ is invariant under spin flips, and let $\de \in \{1, \frac 1 2, \frac 1 3, \ldots\}$. There exists a positive semidefinite matrix $E_\de$, all of whose diagonal entries are at most $13 \de$, such that
\begin{equation}\label{e.concentration}
 V \preceq \frac{5}{2\kappa \de^2} \, \Id + E_\de.
\end{equation}
\end{proposition}

Since the matrix $E_\de$ is positive semidefinite, its entries satisfy $|E_{\de,ij}| \le \sqrt{E_{\de,ii} E_{\de,jj}} \le 13 \de$ for every $i,j \in \mcl V$, and thus
\begin{equation}\label{e.error.matrix}
 \tr E_\de \le 13 \de N
 \quad \text{ and } \quad
 w \cdot E_\de w \le 13 \de \, \|w\|_1^2 \ \text{ for every } w \in \R^N.
\end{equation}
Let $S$ be a nonempty subset of $\mcl V$. Testing the inequality \eqref{e.concentration} against the vector $w = |S|^{-1} \1_S$, we obtain that the variance of the overlap $|S|^{-1} \sum_{i \in S} \si^1_i \si^2_i$ of the two replicas over the set $S$, integrated over the levels, is at most $13 \de + 5/(2 \kappa |S| \de^2)$. For $S = \mcl V$, this is the same estimate as in \cite[Theorem~5.1]{boursier2026free} in the case of a single species. That result is stated for Hamiltonians whose covariance is a function of the overlap and for configurations with a constrained magnetization, but as explained at the end of \cite[Section~5.3]{boursier2026free}, the argument also applies to the full configuration space in the absence of an external field. The point of Proposition~\ref{p.concentration} is that a similar estimate holds for the average of the site overlaps against an arbitrary weight $w$. The proof follows the strategy of \cite[Section~5]{boursier2026free}, which is itself adapted from \cite{aronow2026quantitative}, and keeps track of the full covariance matrix of the site overlaps.

\subsection{The response budget and the realized gain}
The first ingredient is a bound on the response matrices, integrated over the levels. It expresses the fact that each coordinate of the conditional mean $\msf m_r$ is a martingale taking values in $[-1,1]$, whose quadratic variation is governed by the response matrix.

\begin{lemma}[Response budget]\label{l.budget}
The matrix
\begin{equation}\label{e.def.A}
 A := \int_0^1 \E \bigl[ \msf B_r \circ \msf B_r \bigr] \, \d r
\end{equation}
satisfies
\begin{equation}\label{e.response.budget}
 0 \preceq A \preceq \frac{1}{2\kappa} \, \Id.
\end{equation}
\end{lemma}

\begin{proof}
By \eqref{e.response.matrix}, the matrix $\msf B_r$ is positive semidefinite, and thus so is $\msf B_r \circ \msf B_r$, by the Schur product theorem. Hence $A \succeq 0$. By \eqref{e.mean.martingale} and It\^o's isometry, we have, for every $i \in \mcl V$,
\begin{equation*}  
 \E \bigl[ \msf m_{1,i}^2 \bigr] - \E \bigl[ \msf m_{0,i}^2 \bigr] = 2\kappa \int_0^1 \sum_{j \in \mcl V} \E \bigl[ \msf B_{r,ij}^2 \bigr] \, \d r = 2 \kappa \sum_{j \in \mcl V} A_{ij}.
\end{equation*}
Since $\msf m_{1,i}^2 \le 1$, each row sum of the matrix $A$ is at most $1/(2\kappa)$. Since $A$ is symmetric and has nonnegative entries, its eigenvalues are bounded in absolute value by its largest row sum. Indeed, if $A y = \lambda y$ for some $\lambda \in \R$ and $y \in \R^N \setminus \{0\}$, and if $i \in \mcl V$ is such that $|y_i| = \max_j |y_j|$, then $|\lambda| \, |y_i| \le \sum_j A_{ij} |y_j| \le |y_i| \sum_j A_{ij}$. This proves \eqref{e.response.budget}.
\end{proof}

The second ingredient replaces the fluctuations of the site overlaps between two replicas by those of a quantity that only involves the sampled configuration. For every $r \in [0,1]$, we define the random vector $\ell_r \in \R^N$ by
\begin{equation}\label{e.def.gain}
 \ell_{r,i} := 2 \si_i \msf m_{r,i} - \msf m_{r,i}^2 = 1 - (\si_i - \msf m_{r,i})^2 \in [-3,1], \qquad i \in \mcl V.
\end{equation}
The quantity $\ell_{r,i}$ is the reduction of the squared error when $\si_i$ is predicted by $\msf m_{r,i}$ instead of~$0$. It is a site-by-site version of the quantity called the realized gain in prediction in \cite{boursier2026free}. We write $\Cov(\ell_r)$ for the covariance matrix of the random vector $\ell_r$.

\begin{lemma}[Reduction to the realized gain]\label{l.gain}
For every $r \in [0,1]$, we have
\begin{equation}\label{e.covariance.reduction}
 V_r \preceq \E \bigl[ \msf C_r \circ \msf C_r \bigr] + \Cov(\ell_r).
\end{equation}
\end{lemma}

\begin{proof}
We write the two replicas at level $r$ as $\si^1 = \msf m_r + \theta^1$ and $\si^2 = \msf m_r + \theta^2$. Conditionally on~$\mcl G_r$, the random vectors $\theta^1$ and $\theta^2$ are independent and centered, with covariance matrix~$\msf C_r$. The vector $u = \si^1 \circ \si^2$ of site overlaps can be decomposed into
\begin{equation*}  
 u = \msf m_r \circ \msf m_r + \msf m_r \circ \theta^1 + \msf m_r \circ \theta^2 + \theta^1 \circ \theta^2.
\end{equation*}
Conditionally on $\mcl G_r$, the first term is deterministic, and the last three terms are centered and uncorrelated, with covariance matrices $\diag(\msf m_r) \msf C_r \diag(\msf m_r)$ for the second and the third term, and $\msf C_r \circ \msf C_r$ for the last one. The decomposition of the covariance according to the conditioning on $\mcl G_r$ thus gives
\begin{equation}\label{e.V.decomposition}
 V_r = \E \bigl[ \msf C_r \circ \msf C_r \bigr] + 2 \, \E \bigl[ \diag(\msf m_r) \msf C_r \diag(\msf m_r) \bigr] + \Cov(\msf m_r \circ \msf m_r).
\end{equation}
Similarly, writing the sampled configuration as $\si = \msf m_r + \theta$, we have $\ell_r = \msf m_r \circ \msf m_r + 2 \, \msf m_r \circ \theta$, and therefore
\begin{equation*}  
 \Cov(\ell_r) = 4 \, \E \bigl[ \diag(\msf m_r) \msf C_r \diag(\msf m_r) \bigr] + \Cov(\msf m_r \circ \msf m_r).
\end{equation*}
Comparing this identity with \eqref{e.V.decomposition}, we obtain
\begin{equation*}  
 V_r = \E \bigl[ \msf C_r \circ \msf C_r \bigr] + \Cov(\ell_r) - 2 \, \E \bigl[ \diag(\msf m_r) \msf C_r \diag(\msf m_r) \bigr],
\end{equation*}
and \eqref{e.covariance.reduction} follows, since the matrix $\diag(\msf m_r) \msf C_r \diag(\msf m_r)$ is positive semidefinite.
\end{proof}

We finally record two consequences of the inequality $\msf B_r \succeq r \msf C_r$ from \eqref{e.response.matrix}: for every $\de > 0$ and $r \in [\de,1]$, we have
\begin{equation}\label{e.schur.bounds}
 \msf C_r \circ \msf C_r \preceq \de^{-2} \, \msf B_r \circ \msf B_r
 \quad \text{ and } \quad
 \msf B_r \circ \msf C_r \preceq \de^{-1} \, \msf B_r \circ \msf B_r.
\end{equation}
Indeed, the matrices $\msf B_r - \de \msf C_r$, $\msf B_r + \de \msf C_r$ and $\msf B_r$ are positive semidefinite, and thus, by the Schur product theorem, so are the matrices
\begin{align*}
 (\msf B_r - \de \msf C_r) \circ (\msf B_r + \de \msf C_r) & = \msf B_r \circ \msf B_r - \de^2 \, \msf C_r \circ \msf C_r, \\
 \msf B_r \circ (\msf B_r - \de \msf C_r) & = \msf B_r \circ \msf B_r - \de \, \msf B_r \circ \msf C_r.
\end{align*}

\subsection{Concentration of level averages}
For every $a \in L^2([0,1])$, we define the level average of the realized gain
\begin{equation}\label{e.def.level.average}
 \ell_a := \int_0^1 a(r) \, \ell_r \, \d r \in \R^N.
\end{equation}
The goal of this subsection is to show the following estimate, which is the weighted form of \cite[Proposition~5.4]{boursier2026free}.

\begin{lemma}[Variance of level averages]\label{l.level.average}
Assume that the Hamiltonian $H$ is invariant under spin flips. For every $w \in \R^N$ and $a \in L^2([0,1])$, we have
\begin{equation}\label{e.level.average}
 \Var \bigl( w \cdot \ell_a \bigr) \le 4 \int_0^1 a(r)^2 \, \E \bigl[ w \cdot (\msf B_r \circ \msf C_r) w \bigr] \, \d r.
\end{equation}
In other words, we have $\Cov(\ell_a) \preceq 4 \int_0^1 a(r)^2 \, \E [\msf B_r \circ \msf C_r] \, \d r$.
\end{lemma}

As in \cite{boursier2026free}, the main step of the proof consists in bounding the variance of $w \cdot \ell_a$ conditionally on the sampled configuration. Given $\si$, the law of $(g,X)$ has a density with respect to the Gaussian measure $\ga_\kappa$ which, by Lemma~\ref{l.density}, is the exponential of a linear function of $(g,x)$ minus $\int_0^1 U(r,x_r;g) \, \d r$. Since $U$ is convex in $(x,g)$, by \eqref{e.joint.hessian}, this conditional law is log-concave, and the Hessian of minus the logarithm of its density is the inverse covariance of~$\ga_\kappa$ plus the integral over $r$ of the Hessian of $U(r,\cdot\,;\cdot)$. The Brascamp--Lieb inequality bounds the conditional variance of a function of $(g,X)$ by the expectation of its squared gradient, measured in the inverse of this Hessian. The quantity $w \cdot \ell_a$ is a quadratic function of the residuals $\si - \msf m_r$, and $\msf m_r = \nabla U(r,X_r;g)$. Its gradient is therefore an integral over $r$ of the Hessian of $U(r,\cdot\,;\cdot)$ applied to a vector, and the next lemma, which is \cite[Lemma~5.5]{boursier2026free}, shows that the inverse Hessian cancels one of the two Hessians that appear in the squared gradient.

\begin{lemma}[Cancellation of one Hessian]\label{l.algebra}
Let $(Q_r)_{r \in [0,1]}$ be a bounded measurable family of positive semidefinite matrices of the same size, let $a \in L^2([0,1])$, let $(y_r)_{r \in [0,1]}$ be a bounded measurable family of vectors, and let $Q$ be a positive definite matrix such that $Q \succeq \int_0^1 Q_r \, \d r$. The vector $\msf z := \int_0^1 a(r) Q_r y_r \, \d r$ satisfies
\begin{equation*}  
 \msf z \cdot Q^{-1} \msf z \le \int_0^1 a(r)^2 \, y_r \cdot Q_r y_r \, \d r.
\end{equation*}
\end{lemma}

\begin{proof}
For every vector $y$ and every $r \in [0,1]$, we have $(y - a(r) y_r) \cdot Q_r (y - a(r) y_r) \ge 0$. Using also the assumption on $Q$, we obtain that
\begin{equation*}  
 2 \, y \cdot \msf z - y \cdot Q y
 \le \int_0^1 \bigl( 2 a(r) \, y \cdot Q_r y_r - y \cdot Q_r y \bigr) \, \d r
 \le \int_0^1 a(r)^2 \, y_r \cdot Q_r y_r \, \d r.
\end{equation*}
For $y = Q^{-1} \msf z$, the left-hand side of this inequality is $\msf z \cdot Q^{-1} \msf z$.
\end{proof}

The next lemma is the weighted form of \cite[Lemma~5.6]{boursier2026free}, and we follow the proof given there. It does not require the Hamiltonian to be invariant under spin flips.

\begin{lemma}[Concentration given the sampled configuration]\label{l.conditional.variance}
For every $w \in \R^N$, $a \in L^2([0,1])$ and $\tau \in \Sigma_N$, we have
\begin{equation}\label{e.conditional.variance}
 \Var \bigl( w \cdot \ell_a \bigm| \si = \tau \bigr)
 \le 4 \, \E \Ll[ \int_0^1 a(r)^2 \, \bigl( w \circ (\si - \msf m_r) \bigr) \cdot \msf B_r \bigl( w \circ (\si - \msf m_r) \bigr) \, \d r \Bigm| \si = \tau \Rr].
\end{equation}
\end{lemma}

\begin{proof}
We fix $w \in \R^N$, $a \in L^2([0,1])$ and $\tau \in \Sigma_N$, and we decompose the proof into four steps.

\emph{Step 1: the conditional law.} For every $g \in \R^d$ and every continuous path $x = (x_r)_{r \in [0,1]}$ with values in $\R^N$, we set $\theta_r(g,x) := \tau - \nabla U(r,x_r;g)$, and
\begin{align*}
 \varphi(g,x) & := \int_0^1 a(r) \sum_{i \in \mcl V} w_i \bigl( 1 - \theta_{r,i}(g,x)^2 \bigr) \, \d r, \\
 \psi(g,x) & := \int_0^1 a(r)^2 \, \bigl( w \circ \theta_r(g,x) \bigr) \cdot \nabla^2 U(r,x_r;g) \, \bigl( w \circ \theta_r(g,x) \bigr) \, \d r.
\end{align*}
On the event $\{\si = \tau\}$, we have $\theta_r(g,X) = \si - \msf m_r$, by Lemma~\ref{l.response}, so that $\varphi(g,X) = w \cdot \ell_a$, by~\eqref{e.def.gain} and \eqref{e.def.level.average}, and $\psi(g,X)$ is the integral on the right-hand side of \eqref{e.conditional.variance}. Let $\mu_\tau$ denote the conditional law of $(g,X)$ given $\si = \tau$. The inequality \eqref{e.conditional.variance} can thus be rewritten as
\begin{equation}\label{e.conditional.variance.mu}
 \Var_{\mu_\tau}(\varphi) \le 4 \, \E_{\mu_\tau}[\psi].
\end{equation}
By Lemma~\ref{l.density}, the measure $\mu_\tau$ has a density with respect to $\ga_\kappa$ which is proportional to
\begin{equation}\label{e.def.varrho}
 \varrho(g,x) := \exp \Ll( g \cdot v_\tau + x_1 \cdot \tau - \int_0^1 U(r,x_r;g) \, \d r \Rr).
\end{equation}
Since $|\theta_{r,i}| \le 2$ and $0 \preceq \nabla^2 U \preceq (N+c) \, \Id$, by Lemma~\ref{l.U.bounds}, we have
\begin{equation}\label{e.observable.bounds}
 |\varphi| \le 3 \, \|w\|_1 \|a\|_{L^1}
 \quad \text{ and } \quad
 0 \le \psi \le 4 (N+c) |w|^2 \, \|a\|_{L^2}^2.
\end{equation}
Moreover, for every fixed $g$, the functions $\nabla U$ and $\nabla^2 U$ are Lipschitz continuous in $x$, uniformly over $r \in [0,1]$, so that $\varphi(g,\cdot)$ and $\psi(g,\cdot)$ are continuous for the uniform norm on paths.

\emph{Step 2: finite-dimensional approximations.} For every integer $n \ge 1$, let $x^{[n]}$ denote the polygonal interpolation of the path $x$ on the mesh $\{j/n, \, 0 \le j \le n\}$, that is, the continuous path that coincides with $x$ at the points of the mesh and is affine on each interval $[(j-1)/n,j/n]$. We have $\|x^{[n]}\|_\infty \le \|x\|_\infty$, and $x^{[n]}$ converges to $x$ uniformly as $n$ tends to infinity. Let
\begin{equation*}  
 \varrho_n(g,x) := \exp \Ll( g \cdot v_\tau + x_1 \cdot \tau - \int_0^1 U \bigl( r,x^{[n]}_r;g \bigr) \, \d r \Rr),
\end{equation*}
which is the function in \eqref{e.def.varrho} with $x$ replaced by $x^{[n]}$ inside the integral. By \eqref{e.linear.growth} and the Cauchy--Schwarz inequality, there exists a constant $C < +\infty$ such that, for every $n \ge 1$, $g \in \R^d$ and every continuous path $x$,
\begin{equation}\label{e.envelope}
 \varrho_n(g,x) \le \exp \bigl( C (1 + |g| + \|x\|_\infty) \bigr),
\end{equation}
and the same bound holds for $\varrho$. Under $\ga_\kappa$, the random variables $|g|$ and $\|x\|_\infty$ have Gaussian tails, so the right-hand side of \eqref{e.envelope} is integrable with respect to $\ga_\kappa$. Since $U$ is Lipschitz continuous in $x$, the function $\varrho_n$ converges pointwise to $\varrho$ as $n$ tends to infinity. Let $\mu_n$ denote the probability measure whose density with respect to $\ga_\kappa$ is proportional to $\varrho_n$. By the dominated convergence theorem, for every uniformly bounded sequence $(G_n)_{n \ge 1}$ of measurable functions of $(g,x)$ that converges pointwise to a function $G$, we have
\begin{equation}\label{e.moments.convergence}
 \lim_{n \to \infty} \E_{\mu_n}[G_n] = \lim_{n \to \infty} \frac{\int G_n \, \varrho_n \, \d \ga_\kappa}{\int \varrho_n \, \d \ga_\kappa} = \frac{\int G \, \varrho \, \d \ga_\kappa}{\int \varrho \, \d \ga_\kappa} = \E_{\mu_\tau}[G].
\end{equation}
We set $\varphi_n(g,x) := \varphi(g,x^{[n]})$ and $\psi_n(g,x) := \psi(g,x^{[n]})$. By Step 1, these functions satisfy the bounds in \eqref{e.observable.bounds}, and they converge pointwise to $\varphi$ and $\psi$ respectively. Applying \eqref{e.moments.convergence} to the sequences $(\varphi_n)$, $(\varphi_n^2)$ and $(\psi_n)$, we see that in order to prove \eqref{e.conditional.variance.mu}, it suffices to show that, for every $n \ge 1$,
\begin{equation}\label{e.finite.estimate}
 \Var_{\mu_n}(\varphi_n) \le 4 \, \E_{\mu_n}[\psi_n].
\end{equation}

\emph{Step 3: the log-density and the gradient of the observable.} We fix $n \ge 1$, and we write
\begin{equation*}  
 Y := (g, x_0, x_{1/n}, \ldots, x_1) \in \R^{d + (n+1)N}.
\end{equation*}
Under $\ga_\kappa$, the vector $Y$ is a centered Gaussian vector, and its covariance matrix $\Sigma$ is positive definite. Indeed, $g$ is a standard Gaussian vector, and independently of $g$, the initial value $x_0$ and the increments $x_{j/n} - x_{(j-1)/n}$, $1 \le j \le n$, are independent centered Gaussian vectors with covariance matrices $2 \kappa \, \Id$ and $\frac{2\kappa}{n} \, \Id$ respectively. The path $x^{[n]}$ is a linear function of $Y$, so the functions $\varrho_n$, $\varphi_n$ and $\psi_n$ depend on $(g,x)$ only through $Y$. Under $\mu_n$, the law of $Y$ therefore has a density with respect to the Lebesgue measure which is proportional to $e^{-\Phi_n}$, where
\begin{equation*}  
 \Phi_n(Y) := \frac 1 2 \, Y \cdot \Sigma^{-1} Y - g \cdot v_\tau - x_1 \cdot \tau + \int_0^1 U \bigl( r,x^{[n]}_r;g \bigr) \, \d r.
\end{equation*}
For every $r \in [0,1]$, let $Q_r := \nabla_Y^2 \bigl[ U(r,x^{[n]}_r;g) \bigr]$. Since the mapping $Y \mapsto (x^{[n]}_r,g)$ is linear, the matrix $Q_r$ is positive semidefinite, by \eqref{e.joint.hessian}, and it is bounded and continuous in $(r,Y)$. The function $\Phi_n$ is smooth, and
\begin{equation}\label{e.conditional.curvature}
 \nabla^2 \Phi_n = Q := \Sigma^{-1} + \int_0^1 Q_r \, \d r \succeq \Sigma^{-1}.
\end{equation}
Let $J$ be the linear map from $\R^N$ to $\R^{d + (n+1)N}$ defined by $J y := (0,y,\ldots,y)$. Replacing $Y$ by $Y + J y$ leaves $g$ unchanged and shifts the path $x^{[n]}$ by the vector $y$. Differentiating the mapping $y \mapsto U(r,x^{[n]}_r + y;g)$ once and twice at $y = 0$, we thus obtain that
\begin{equation}\label{e.shift.identities}
 J^{\msf T} \, \nabla_Y \bigl[ U(r,x^{[n]}_r;g) \bigr] = \nabla U(r,x^{[n]}_r;g), \qquad
 J^{\msf T} Q_r J = \nabla^2 U(r,x^{[n]}_r;g).
\end{equation}
Let $\theta^{[n]}_r := \theta_r(g,x^{[n]}) = \tau - \nabla U(r,x^{[n]}_r;g)$. By the first identity in \eqref{e.shift.identities}, the Jacobian matrix of~$\theta^{[n]}_r$, as a function of $Y$, is $-J^{\msf T} Q_r$. Since $\varphi_n$ is the integral over $r \in [0,1]$ of $a(r)$ times $\sum_i w_i - \theta^{[n]}_r \cdot \diag(w) \theta^{[n]}_r$, and since the matrix $Q_r$ is symmetric, we deduce that
\begin{equation}\label{e.gradient}
 \nabla_Y \varphi_n = 2 \int_0^1 a(r) \, Q_r J \bigl( w \circ \theta^{[n]}_r \bigr) \, \d r.
\end{equation}
In particular, the function $\varphi_n$ is smooth, and its gradient is bounded.

\emph{Step 4: the Brascamp--Lieb inequality.} We use the Brascamp--Lieb inequality \cite[Theorem~4.1]{brascamp1976extensions} in the following form: if a probability measure on a Euclidean space has a density proportional to $e^{-\Phi}$, where $\Phi$ is smooth and satisfies $\nabla^2 \Phi \succeq \lambda \, \Id$ for some $\lambda > 0$, then for every smooth function $G$ with bounded gradient, the variance of $G$ under this measure is at most the expectation of $\nabla G \cdot (\nabla^2 \Phi)^{-1} \nabla G$. By \eqref{e.conditional.curvature}, we can apply this inequality to the law of $Y$ under $\mu_n$ and to the function $\varphi_n$. Using also \eqref{e.gradient}, Lemma~\ref{l.algebra} with $y_r := J(w \circ \theta^{[n]}_r)$, and then the second identity in~\eqref{e.shift.identities}, we obtain
\begin{align*}
 \Var_{\mu_n}(\varphi_n)
 & \le \E_{\mu_n} \bigl[ \nabla_Y \varphi_n \cdot Q^{-1} \, \nabla_Y \varphi_n \bigr] \\
 & \le 4 \, \E_{\mu_n} \Ll[ \int_0^1 a(r)^2 \, \bigl( w \circ \theta^{[n]}_r \bigr) \cdot \nabla^2 U(r,x^{[n]}_r;g) \, \bigl( w \circ \theta^{[n]}_r \bigr) \, \d r \Rr].
\end{align*}
The right-hand side of this inequality is $4 \, \E_{\mu_n}[\psi_n]$. This is \eqref{e.finite.estimate}, and the proof is complete.
\end{proof}

\begin{proof}[Proof of Lemma~\ref{l.level.average}]
We first show that the random variable $w \cdot \ell_a$ is independent of the sampled configuration $\si$. Let $\tau' \in \Sigma_N$, let $T_{\tau'} := \diag(\tau')$, so that $T_{\tau'} x = \tau' \circ x$ for every $x \in \R^N$, and let $O_{\tau'}$ be an orthogonal matrix of size $d$ such that $O_{\tau'} v_\si = v_{\tau' \circ \si}$ for every $\si \in \Sigma_N$. Such a matrix exists since the Hamiltonian $H$ is invariant under spin flips. The matrix $T_{\tau'}$ is orthogonal and satisfies $T_{\tau'} \Sigma_N = \Sigma_N$, so Lemma~\ref{l.symmetries} applies to the pair of matrices $(T_{\tau'}, O_{\tau'})$. Hence the law of $(g,X,\si)$ is invariant under the transformation
\begin{equation}\label{e.flip}
 (g,x,\si) \mapsto (O_{\tau'} g, \, \tau' \circ x, \, \tau' \circ \si),
\end{equation}
and moreover, $\nabla U(r, \tau' \circ x; O_{\tau'} g) = \tau' \circ \nabla U(r,x;g)$. By Lemma~\ref{l.response} and \eqref{e.def.gain}, we have
\begin{equation*}  
 \ell_{r,i} = 1 - \bigl( \si_i - \dr_{x_i} U(r,X_r;g) \bigr)^2,
\end{equation*}
and this expression is unchanged if $(g,X,\si)$ is replaced by its image under the transformation~\eqref{e.flip}, since the quantity between parentheses is then multiplied by $\tau'_i \in \{-1,1\}$. The random variable $w \cdot \ell_a$ is therefore a function of $(g,X,\si)$ that is invariant under \eqref{e.flip}. It follows that, for every bounded measurable function $\phi : \R \to \R$ and every $\tau \in \Sigma_N$,
\begin{equation*}  
 \E \bigl[ \phi(w \cdot \ell_a) \, \1_{\{\si = \tau\}} \bigr] = \E \bigl[ \phi(w \cdot \ell_a) \, \1_{\{\si = \tau' \circ \tau\}} \bigr].
\end{equation*}
Since $\tau'$ is arbitrary, the conditional law of $w \cdot \ell_a$ given $\si = \tau$ does not depend on $\tau \in \Sigma_N$, that is, the random variable $w \cdot \ell_a$ is independent of $\si$. In particular, for every $\tau \in \Sigma_N$, we have
\begin{equation*}  
 \Var \bigl( w \cdot \ell_a \bigr) = \Var \bigl( w \cdot \ell_a \bigm| \si = \tau \bigr).
\end{equation*}
Averaging the inequality \eqref{e.conditional.variance} of Lemma~\ref{l.conditional.variance} over the law of $\si$, we thus get
\begin{equation*}  
 \Var \bigl( w \cdot \ell_a \bigr) \le 4 \int_0^1 a(r)^2 \, \E \Ll[ \bigl( w \circ (\si - \msf m_r) \bigr) \cdot \msf B_r \bigl( w \circ (\si - \msf m_r) \bigr) \Rr] \, \d r.
\end{equation*}
Conditionally on $\mcl G_r$, the matrix $\msf B_r$ is fixed, and the vector $\si - \msf m_r$ is centered with covariance matrix $\msf C_r$. Hence
\begin{equation*}
 \E \Ll[ \bigl( w \circ (\si - \msf m_r) \bigr) \cdot \msf B_r \bigl( w \circ (\si - \msf m_r) \bigr) \Bigm| \mcl G_r \Rr]
 = \sum_{i,j \in \mcl V} w_i w_j \msf B_{r,ij} \msf C_{r,ij}
 = w \cdot (\msf B_r \circ \msf C_r) w,
\end{equation*}
and this completes the proof of \eqref{e.level.average}.
\end{proof}

\subsection{From level averages to individual levels}
We now combine the results of the previous two subsections to prove Proposition~\ref{p.concentration}.

\begin{proof}[Proof of Proposition~\ref{p.concentration}]
We fix $\de \in \{1, \frac 1 2, \frac 1 3, \ldots\}$. For every integer $k \in \{1, \ldots, \de^{-1} - 1\}$, let $I_k := [k\de, (k+1)\de)$. These intervals form a partition of $[\de,1)$, and there is no such interval if $\de = 1$. For every such $k$, let
\begin{equation*}  
 \bar \ell_k := \frac 1 \de \int_{I_k} \ell_r \, \d r
\end{equation*}
be the average of the realized gain over the levels in $I_k$, which is the vector $\ell_a$ defined in~\eqref{e.def.level.average} for $a = \de^{-1} \1_{I_k}$. We have the identity
\begin{equation}\label{e.interval.covariance}
 \int_{I_k} \Cov(\ell_r) \, \d r = \de \, \Cov(\bar \ell_k) + \frac{1}{2\de} \int_{I_k} \int_{I_k} \Cov(\ell_r - \ell_t) \, \d r \, \d t,
\end{equation}
which splits the covariance over the interval $I_k$ into that of the average and that of the fluctuations around the average. The identity \eqref{e.interval.covariance} can be checked by expanding the right-hand side, after testing against an arbitrary vector. By Lemma~\ref{l.level.average} and the second inequality in \eqref{e.schur.bounds}, we have
\begin{equation*}  
 \de \, \Cov(\bar \ell_k) \preceq \frac 4 \de \int_{I_k} \E \bigl[ \msf B_r \circ \msf C_r \bigr] \, \d r \preceq \frac{4}{\de^2} \int_{I_k} \E \bigl[ \msf B_r \circ \msf B_r \bigr] \, \d r.
\end{equation*}
Summing over $k$ and recalling the definition of the matrix $A$ in \eqref{e.def.A}, we obtain
\begin{equation*}  
 \sum_{k=1}^{\de^{-1} - 1} \de \, \Cov(\bar \ell_k) \preceq \frac{4}{\de^2} \, A.
\end{equation*}
By the first inequality in \eqref{e.schur.bounds}, we also have
\begin{equation*}  
 \int_\de^1 \E \bigl[ \msf C_r \circ \msf C_r \bigr] \, \d r \preceq \frac{1}{\de^2} \, A.
\end{equation*}
We now integrate the inequality \eqref{e.covariance.reduction} of Lemma~\ref{l.gain} over $r \in [0,1]$, and use \eqref{e.interval.covariance} and the last two displays for the levels in $[\de,1]$. This gives
\begin{equation*}  
 V \preceq \frac{5}{\de^2} \, A + E_\de,
\end{equation*}
where
\begin{equation}\label{e.def.E}
 E_\de := \int_0^\de \E \bigl[ \msf C_r \circ \msf C_r \bigr] \, \d r + \int_0^\de \Cov(\ell_r) \, \d r
 + \sum_{k=1}^{\de^{-1} - 1} \frac{1}{2\de} \int_{I_k} \int_{I_k} \Cov(\ell_r - \ell_t) \, \d r \, \d t.
\end{equation}
Each of the three terms in this sum is a positive semidefinite matrix. By Lemma~\ref{l.budget}, we have $5 \de^{-2} A \preceq 5/(2\kappa \de^2) \, \Id$, and this proves \eqref{e.concentration}.

It remains to show that the diagonal entries of the matrix $E_\de$ are at most $13 \de$. We fix $i \in \mcl V$, and we estimate the contribution to $E_{\de,ii}$ of each of the three terms in \eqref{e.def.E}. For the first term, the entry of index $(i,i)$ of the matrix $\msf C_r \circ \msf C_r$ is $\msf C_{r,ii}^2$, which is at most $1$, by \eqref{e.trace.covariance}. The contribution of the first term is therefore at most $\de$. For the second term, the entry of index $(i,i)$ of the matrix $\Cov(\ell_r)$ is the variance of $\ell_{r,i}$. By \eqref{e.def.gain}, the random variable $\ell_{r,i}$ takes values in an interval of length $4$, so its variance is at most $4$, and the contribution of the second term is at most $4 \de$.

For the third term, we observe that, by \eqref{e.def.gain}, we have for every $r,t \in [0,1]$ that
\begin{equation*}  
 \ell_{r,i} - \ell_{t,i} = (\msf m_{r,i} - \msf m_{t,i}) (2 \si_i - \msf m_{r,i} - \msf m_{t,i}),
\end{equation*}
and the second factor is at most $4$ in absolute value. By \eqref{e.p.increment}, we thus have, for every $t \le r$,
\begin{equation*}  
 \Var \bigl( \ell_{r,i} - \ell_{t,i} \bigr) \le 16 \, \E \bigl[ (\msf m_{r,i} - \msf m_{t,i})^2 \bigr] = 16 \bigl( p_i(r) - p_i(t) \bigr).
\end{equation*}
Since the function $p_i$ is nondecreasing, for every $k \in \{1, \ldots, \de^{-1} - 1\}$ and $r,t \in I_k$, we have $|p_i(r) - p_i(t)| \le p_i((k+1)\de) - p_i(k\de)$, and therefore
\begin{equation*}  
 \frac{1}{2\de} \int_{I_k} \int_{I_k} \Var \bigl( \ell_{r,i} - \ell_{t,i} \bigr) \, \d r \, \d t \le 8 \de \, \bigl( p_i((k+1)\de) - p_i(k\de) \bigr).
\end{equation*}
The sum over $k$ of the differences $p_i((k+1)\de) - p_i(k\de)$ is equal to $p_i(1) - p_i(\de)$, which is at most $1$. The contribution of the third term is therefore at most $8 \de$. Summing the three contributions, we conclude that $E_{\de,ii} \le 13 \de$.
\end{proof}

%
%
%
%
\section{Interpolation between the two models}\label{s.interpolation}

In this section, we introduce the interpolation between the Edwards--Anderson and the Sherrington--Kirkpatrick models, and we bound the difference between the two free energies in terms of the matrix $V$ of \eqref{e.def.V} associated with the interpolating Hamiltonians.

\subsection{The interpolating Hamiltonian}
From now on, $G = (\mcl V, \mcl E)$ is a finite simple vertex-transitive graph with $N$ vertices and degree $z \ge 1$, as in the introduction, and $\be \ge 0$ is fixed. We write $\mcl P$ for the set of unordered pairs of distinct vertices, so that $\mcl E \subseteq \mcl P$. For $\si, \tau \in \Sigma_N$, we define the overlap of $\si$ and $\tau$ and their link overlap by
\begin{equation}\label{e.def.overlaps}
 R(\si,\tau) := \frac 1 N \sum_{i \in \mcl V} \si_i \tau_i
 \quad \text{ and } \quad
 R_\link(\si,\tau) := \frac{1}{|\mcl E|} \sum_{\{i,j\} \in \mcl E} \si_i \si_j \tau_i \tau_j.
\end{equation}
Since $|\mcl E| = Nz/2$, we have, with $u := \si \circ \tau$,
\begin{equation}\label{e.overlaps.matrix}
 R(\si,\tau)^2 = \frac 1 N \, u \cdot \Pi u \quad \text{ and } \quad R_\link(\si,\tau) = \frac 1 N \, u \cdot K u.
\end{equation}
A direct computation from the definitions \eqref{e.def.HG} and \eqref{e.def.SK} gives, for every $\si, \tau \in \Sigma_N$,
\begin{equation}\label{e.covariances}
 \E \bigl[ H_G(\si) H_G(\tau) \bigr] = \frac N 2 \, R_\link(\si,\tau), \qquad
 \E \bigl[ H_{\SK,N}(\si) H_{\SK,N}(\tau) \bigr] = \frac N 2 \, R(\si,\tau)^2 - \frac 1 2.
\end{equation}
In order to remove the constant $-\frac 1 2$ from the second identity in \eqref{e.covariances}, we let $g_\star$ be a standard Gaussian random variable, and we set
\begin{equation}\label{e.def.hat.SK}
 \hat H_{\SK,N}(\si) := H_{\SK,N}(\si) + \frac{g_\star}{\sqrt 2}, \qquad \si \in \Sigma_N.
\end{equation}
We assume that the random variables $(g_{ij})_{\{i,j\} \in \mcl E}$, $(g'_{ij})_{\{i,j\} \in \mcl P}$ and $g_\star$ are independent. The covariance of $\hat H_{\SK,N}$ is $\frac N 2 R^2$. Moreover, since the additional term in \eqref{e.def.hat.SK} is centered and does not depend on $\si$, replacing $H_{\SK,N}$ by $\hat H_{\SK,N}$ in the definition of $F_{\SK,N}(\be)$ does not change this quantity. For every $s \in [0,1]$, we define the interpolating Hamiltonian
\begin{equation}\label{e.def.interpolation}
 \msf H_s(\si) := \be \sqrt{s} \, H_G(\si) + \be \sqrt{1-s} \, \hat H_{\SK,N}(\si), \qquad \si \in \Sigma_N.
\end{equation}
It is a centered Gaussian field with covariance
\begin{equation*}  
 \E \bigl[ \msf H_s(\si) \msf H_s(\tau) \bigr] = \frac{\be^2 N}{2} \Ll( s \, R_\link(\si,\tau) + (1-s) \, R(\si,\tau)^2 \Rr),
\end{equation*}
and since $R_\link(\si,\si) = R(\si,\si) = 1$, the variance of $\msf H_s(\si)$ is $\be^2 N/2$ for every $\si \in \Sigma_N$.

The Hamiltonian $\msf H_s$ is of the form \eqref{e.def.gaussian}. Indeed, let $\R^d := \R^{\mcl E} \times \R^{\mcl P} \times \R$, let
\begin{equation*}  
 g := \Ll( (g_{ij})_{\{i,j\} \in \mcl E}, \, (g'_{ij})_{\{i,j\} \in \mcl P}, \, g_\star \Rr),
\end{equation*}
which is a standard Gaussian vector in $\R^d$, and for every $\si \in \Sigma_N$, let
\begin{equation}\label{e.gram}
\begin{gathered}
 v^1_\si := \Ll( \frac{\si_i \si_j}{\sqrt z} \Rr)_{\{i,j\} \in \mcl E}, \qquad
 v^0_\si := \Ll( \Ll( \frac{\si_i \si_j}{\sqrt N} \Rr)_{\{i,j\} \in \mcl P}, \, \frac{1}{\sqrt 2} \Rr), \\
 v_\si := \Ll( \be \sqrt s \, v^1_\si, \, \be \sqrt{1-s} \, v^0_\si \Rr).
\end{gathered}
\end{equation}
Then $\msf H_s(\si) = g \cdot v_\si$, and for every $\si, \tau \in \Sigma_N$, we have
\begin{equation}\label{e.gram.products}
 v^1_\si \cdot v^1_\tau = \frac N 2 \, R_\link(\si,\tau), \qquad
 v^0_\si \cdot v^0_\tau = \frac N 2 \, R(\si,\tau)^2, \qquad
 |v_\si|^2 = \frac{\be^2 N}{2}.
\end{equation}
The results of Section~\ref{s.branch} therefore apply to the Hamiltonian $H = \msf H_s$, with $c = \be^2 N/2$. For every $\kappa > 0$, we thus have at our disposal the function $U$, the branch $X$, the sampled configuration $\si$, the Gibbs measures $\langle \cdot \rangle_r$, the quantities $\msf m_r$, $\msf C_r$ and $\msf B_r$ of \eqref{e.def.posterior}, and the matrices $V_r$ and $V$ of Section~\ref{s.concentration}. All these objects depend on $s$ and on $\kappa$. We keep this dependence implicit most of the time, except that we write $\langle \cdot \rangle_{s,r}$ for the Gibbs measure at level $r$ when the dependence on $s$ needs to be displayed.

The Hamiltonian $\msf H_s$ has two families of symmetries. The first one consists of the spin flips. For every $\tau \in \Sigma_N$, let $O_\tau$ be the diagonal matrix of size $d$ that multiplies the coordinate indexed by~$\{i,j\}$ by $\tau_i \tau_j$, in each of the first two blocks of $\R^d = \R^{\mcl E} \times \R^{\mcl P} \times \R$, and leaves the last coordinate unchanged. This matrix is orthogonal. Since the coordinate of $v_\si$ indexed by $\{i,j\}$ is proportional to $\si_i \si_j$, and since its last coordinate does not depend on $\si$, we have $O_\tau v_\si = v_{\tau \circ \si}$ for every $\si \in \Sigma_N$. The Hamiltonian $\msf H_s$ is therefore invariant under spin flips, in the sense given in Section~\ref{s.concentration}, and Proposition~\ref{p.concentration} applies to it. The second family consists of the automorphisms of the graph $G$. For every such automorphism $\pi$, let $T_\pi$ be the permutation matrix such that $(T_\pi x)_{\pi(i)} = x_i$ for every $x \in \R^N$ and $i \in \mcl V$, and let $O_\pi$ be the permutation matrix of size $d$ that sends the coordinate indexed by $\{i,j\}$ to the coordinate indexed by $\{\pi(i),\pi(j)\}$, in each of the first two blocks, and leaves the last coordinate unchanged. This is well defined since $\pi$ preserves the set of edges $\mcl E$. These two matrices are orthogonal, and we have $T_\pi \Sigma_N = \Sigma_N$ and $O_\pi v_\si = v_{T_\pi \si}$ for every $\si \in \Sigma_N$. Lemma~\ref{l.symmetries} therefore applies to the pair $(T_\pi, O_\pi)$, and we now use this to show that the mean overlap is the same at every site.

\begin{lemma}[Homogeneity of the mean overlap]\label{l.mean.overlap}
For every $s \in [0,1]$, $\kappa > 0$, $r \in [0,1]$ and $i \in \mcl V$, the quantities defined in \eqref{e.def.p} satisfy $p_i(r) = p(r)$. In other words, the mean of the vector $\si^1 \circ \si^2$ under $\E \langle \cdot \rangle_r$ is the constant vector $p(r) \, \1$.
\end{lemma}

\begin{proof}
Let $\pi$ be an automorphism of $G$. By Lemma~\ref{l.symmetries}, the pair $(O_\pi g, T_\pi X)$ has the same law as $(g,X)$, and moreover, we have
\begin{equation*}  
 \nabla U(r, T_\pi X_r; O_\pi g) = T_\pi \nabla U(r,X_r;g) = T_\pi \msf m_r,
\end{equation*}
where we used Lemma~\ref{l.response} in the last step. Hence the random vectors $T_\pi \msf m_r$ and $\msf m_r$ have the same law. Since $(T_\pi \msf m_r)_{\pi(i)} = \msf m_{r,i}$, this implies that $p_{\pi(i)}(r) = p_i(r)$. The graph $G$ being vertex-transitive, we conclude that $p_i(r)$ does not depend on $i \in \mcl V$, and it is thus equal to its average $p(r)$ over $i \in \mcl V$.
\end{proof}

\subsection{The interpolation bound}
For every $s \in [0,1]$ and $\kappa \ge 0$, we write
\begin{equation*}  
 F_s(\kappa) := F(\msf H_s;\kappa),
\end{equation*}
where we recall that the enriched free energy $F(H;\kappa)$ is defined in \eqref{e.def.enriched} for $\kappa > 0$, and that $F(H;0)$ is the free energy defined in \eqref{e.def.free.energy}. By the discussion below \eqref{e.def.hat.SK}, we have
\begin{equation}\label{e.endpoints}
 F_1(0) = F_G(\be) \quad \text{ and } \quad F_0(0) = F_{\SK,N}(\be).
\end{equation}
For every $s \in [0,1]$ and $\kappa > 0$, we also define
\begin{equation}\label{e.def.defect}
 \mcl D_s := \int_0^1 \E \bigl\langle R_\link - R^2 \bigr\rangle_{s,r} \, \d r,
\end{equation}
where $R_\link$ and $R$ are evaluated at the pair of replicas $(\si^1,\si^2)$. We call $\mcl D_s$ the \emph{defect}: it measures the discrepancy between the link overlap and the square of the overlap, on average over the levels. This quantity depends on $\kappa$, although the notation does not display it. Since $|R_\link| \le 1$ and $0 \le R^2 \le 1$, we have $|\mcl D_s| \le 2$.

\begin{proposition}[Interpolation bound]\label{p.interpolation}
For every $\kappa > 0$, the function $s \mapsto F_s(\kappa)$ is continuous on $[0,1]$ and differentiable on $(0,1)$, and for every $s \in (0,1)$, we have
\begin{equation}\label{e.interpolation.derivative}
 \frac{\d}{\d s} F_s(\kappa) = \frac{\be^2}{4} \, \mcl D_s.
\end{equation}
As a consequence, for every $\kappa > 0$, we have
\begin{equation}\label{e.master}
 \bigl| F_G(\be) - F_{\SK,N}(\be) \bigr| \le \frac 3 2 \kappa + \frac{\be^2}{4} \sup_{s \in (0,1)} |\mcl D_s|.
\end{equation}
\end{proposition}

\begin{proof}
We fix $\kappa > 0$. We write $g = (g^1,g^0)$ with $g^1 \in \R^{\mcl E}$ and $g^0 \in \R^{\mcl P} \times \R$, and for every $s \in [0,1]$, we set $\msf g_s := (\be \sqrt s \, g^1, \be \sqrt{1-s} \, g^0)$. Let $\mcl I_1$ and $\mcl I_0$ denote the sets that index the coordinates of $g^1$ and of $g^0$ respectively, and for every $a \in \mcl I_1 \cup \mcl I_0$ and $\si \in \Sigma_N$, let $h_a(\si)$ denote the coordinate of the vector $(v^1_\si, v^0_\si)$ of \eqref{e.gram} indexed by $a$. We have
\begin{equation}\label{e.H.coordinates}
 \msf H_s(\si) = \msf g_s \cdot (v^1_\si, v^0_\si) = \sum_{a \in \mcl I_1 \cup \mcl I_0} \msf g_{s,a} \, h_a(\si).
\end{equation}
For every $y \in \R^d$, we denote by $\msf U(\cdot,\cdot\,;y)$ the solution of \eqref{e.branch.pde} with the terminal condition
\begin{equation*}  
 \msf U(1,x;y) := \log \sum_{\si \in \Sigma_N} \exp \bigl( y \cdot (v^1_\si, v^0_\si) + x \cdot \si \bigr), \qquad x \in \R^N.
\end{equation*}
This is the function $U$ of Section~\ref{s.branch} associated with the family of vectors $(v^1_\si, v^0_\si)_{\si \in \Sigma_N}$, which have a constant norm, by \eqref{e.gram.products}. By part~(4) of Proposition~\ref{p.pde}, the function $(x,y) \mapsto \msf U(0,x;y)$ is therefore smooth, and by Lemma~\ref{l.U.bounds}, its first and second derivatives are bounded. It follows that the function
\begin{equation*}  
 \Psi(y) := \E \bigl[ \msf U(0,X_0;y) \bigr], \qquad y \in \R^d,
\end{equation*}
is twice continuously differentiable, with bounded first and second derivatives, which can be computed by differentiating under the expectation. By \eqref{e.H.coordinates}, the function $U$ associated with the Hamiltonian $\msf H_s$ is given by $U(r,x;g) = \msf U(r,x;\msf g_s)$. Since $g$ and $X_0$ are independent, we thus have
\begin{equation}\label{e.F.Psi}
 F_s(\kappa) = 2\kappa - \frac 1 N \, \E \bigl[ \Psi(\msf g_s) \bigr].
\end{equation}
In particular, the function $s \mapsto F_s(\kappa)$ is continuous on $[0,1]$, since $\Psi$ is Lipschitz continuous. Moreover, a Gaussian integration by parts shows that this function is differentiable on $(0,1)$, and that for every $s \in (0,1)$,
\begin{equation}\label{e.gaussian.ibp}
 \frac{\d}{\d s} \, \E \bigl[ \Psi(\msf g_s) \bigr] = \frac{\be^2}{2} \, \E \Ll[ \sum_{a \in \mcl I_1} \dr_{y_a}^2 \Psi(\msf g_s) - \sum_{a \in \mcl I_0} \dr_{y_a}^2 \Psi(\msf g_s) \Rr].
\end{equation}
We now identify the second derivatives of $\Psi$. Let $a \in \mcl I_1 \cup \mcl I_0$. By \eqref{e.H.coordinates}, shifting the coordinate of $\msf g_s$ indexed by $a$ by $y \in \R$ amounts to adding $y h_a(\si)$ to the Hamiltonian $\msf H_s(\si)$. The second derivative with respect to $y_a$ of the function $\msf U(0,X_0;\cdot)$, evaluated at~$\msf g_s$, is therefore the response $\Xi_0(h_a)$ defined in \eqref{e.def.response}, for the Hamiltonian $H = \msf H_s$. Using also \eqref{e.response.second} at $r = 0$, we get
\begin{equation*}  
 \E \bigl[ \dr_{y_a}^2 \Psi(\msf g_s) \bigr] = \E \bigl[ \Xi_0(h_a) \bigr] = \int_0^1 \E \bigl[ \Var_t(h_a) \bigr] \, \d t.
\end{equation*}
For every $t \in [0,1]$, since the replicas $\si^1$ and $\si^2$ are conditionally independent given $\mcl G_t$, we have $\Var_t(h_a) = \langle h_a(\si^1)^2 - h_a(\si^1) h_a(\si^2) \rangle_{s,t}$, and thus, by \eqref{e.gram.products},
\begin{equation*}  
 \sum_{a \in \mcl I_1} \Var_t(h_a) = \frac N 2 \bigl\langle 1 - R_\link \bigr\rangle_{s,t}
 \quad \text{ and } \quad
 \sum_{a \in \mcl I_0} \Var_t(h_a) = \frac N 2 \bigl\langle 1 - R^2 \bigr\rangle_{s,t}.
\end{equation*}
Combining the last two displays with \eqref{e.gaussian.ibp}, we obtain
\begin{equation*}  
 \frac{\d}{\d s} \, \E \bigl[ \Psi(\msf g_s) \bigr] = \frac{\be^2 N}{4} \int_0^1 \E \bigl\langle R^2 - R_\link \bigr\rangle_{s,t} \, \d t = - \frac{\be^2 N}{4} \, \mcl D_s,
\end{equation*}
and \eqref{e.interpolation.derivative} follows, by \eqref{e.F.Psi}.

We now show \eqref{e.master}. By \eqref{e.endpoints}, we have
\begin{equation*}  
 F_G(\be) - F_{\SK,N}(\be) = \bigl( F_1(\kappa) - F_0(\kappa) \bigr) - \bigl( F_1(\kappa) - F_1(0) \bigr) + \bigl( F_0(\kappa) - F_0(0) \bigr).
\end{equation*}
By Lemma~\ref{l.field.cost}, the last two differences on the right-hand side both belong to $[0, \frac 3 2 \kappa]$. Since they have the same sign, their contribution is at most $\frac 3 2 \kappa$ in absolute value. By the mean value theorem and \eqref{e.interpolation.derivative}, the absolute value of the first difference is at most $\frac{\be^2}{4} \sup_{s \in (0,1)} |\mcl D_s|$.
\end{proof}

\subsection{The defect in terms of overlap covariances}
We now fix $s \in [0,1]$ and $\kappa > 0$, and we recall that $V_r$ and $V$ denote the matrices defined in Section~\ref{s.concentration}, for the Hamiltonian $H = \msf H_s$ defined in \eqref{e.def.interpolation}. The next lemma expresses the defect $\mcl D_s$ defined in \eqref{e.def.defect} in terms of the matrix $V$. Its proof is the only place where vertex transitivity is used, through Lemma~\ref{l.mean.overlap}.

\begin{lemma}[Mean cancellation]\label{l.mean.cancellation}
We have
\begin{equation}\label{e.mean.cancellation}
 \mcl D_s = \frac 1 N \tr \bigl( (K - \Pi) V \bigr).
\end{equation}
\end{lemma}

\begin{proof}
By \eqref{e.overlaps.matrix}, we have $R_\link - R^2 = \frac 1 N \, u \cdot (K - \Pi) u$, with $u = \si^1 \circ \si^2$. By Lemma~\ref{l.mean.overlap}, the mean of the vector $u$ under $\E \langle \cdot \rangle_r$ is $p(r) \1$, and thus
\begin{equation*}  
 \E \bigl\langle u \cdot (K - \Pi) u \bigr\rangle_r = \tr \bigl( (K - \Pi) V_r \bigr) + p(r)^2 \, \1 \cdot (K - \Pi) \1.
\end{equation*}
The last term vanishes, since $K \1 = \Pi \1 = \1$. Integrating over $r \in [0,1]$, we obtain \eqref{e.mean.cancellation}.
\end{proof}

Since $\tr(\Pi V) = N^{-1} \, \1 \cdot V \1$, the identity \eqref{e.mean.cancellation} can be rewritten as
\begin{equation*}  
 \mcl D_s = \frac 1 N \tr(KV) - \frac{1}{N^2} \, \1 \cdot V \1.
\end{equation*}
The first term is the average over the sites $i \in \mcl V$ of the covariance between the overlap at $i$ and the average overlap over the neighbors of $i$, integrated over the levels; the second term is the variance of the overlap $R$, integrated over the levels. 

%
%
%
%
\section{Spectral estimates and proofs of the main results}\label{s.spectral}

In this section, we combine the matrix inequality of Proposition~\ref{p.concentration} with information on the spectrum of the matrix $K$ to estimate the defect $\mcl D_s$, and we prove Theorems~\ref{t.torus}, \ref{t.general} and~\ref{t.cartesian}. Throughout the section, $G = (\mcl V, \mcl E)$ is a finite simple vertex-transitive graph with $N$ vertices and degree $z \ge 1$, and we use the notation of Section~\ref{s.interpolation}.

\subsection{Reduction to a spectral estimate}
Let $\Sp(K) \subseteq [-1,1]$ denote the set of eigenvalues of $K$, and for every $\lambda \in \Sp(K)$, let~$\Theta_\lambda$ denote the orthogonal projection onto the eigenspace of $K$ associated with $\lambda$, so that
\begin{equation}\label{e.spectral.decomposition}
 K = \sum_{\lambda \in \Sp(K)} \lambda \, \Theta_\lambda
 \quad \text{ and } \quad
 \sum_{\lambda \in \Sp(K)} \Theta_\lambda = \Id.
\end{equation}
We denote by $\nu$ the probability measure on the finite set $\Sp(K)$ such that, for every $\lambda \in \Sp(K)$,
\begin{equation*}  
 \nu(\{\lambda\}) := \frac 1 N \tr \Theta_\lambda.
\end{equation*}
In other words, $\nu$ is the empirical measure of the eigenvalues of $K$, counted with multiplicity. We call it the \emph{spectral measure} of $K$. For two measures $\mu$ and $\mu'$ on $\Sp(K)$, we write $\mu \le \mu'$ to mean that $\mu(\{\lambda\}) \le \mu'(\{\lambda\})$ for every $\lambda \in \Sp(K)$.

\begin{lemma}[Spectral reduction]\label{l.reduction}
Let $s \in [0,1]$, $\kappa > 0$ and $\de \in \{1, \frac 1 2, \frac 1 3, \ldots\}$, and let $\Lambda := 5/(2\kappa\de^2)$. There exists a measure $\mu$ on $\Sp(K)$ with total mass at most $1$ such that $\mu \le \Lambda \, \nu$ and
\begin{equation}\label{e.spectral.reduction}
 |\mcl D_s| \le 13 \de + \int |\lambda| \, \d \mu(\lambda).
\end{equation}
\end{lemma}

\begin{proof}
Since $K \1 = \1$, the vector $\1$ belongs to the eigenspace of $K$ associated with the eigenvalue $1$. For every $\lambda \in \Sp(K)$, we therefore have $\Theta_\lambda \Pi = \Pi \Theta_\lambda$, this matrix being equal to $\Pi$ if $\lambda = 1$, and to $0$ otherwise. It follows that the matrix $\Theta'_\lambda := \Theta_\lambda (\Id - \Pi)$ is an orthogonal projection, and by \eqref{e.spectral.decomposition} and the identity $K \Pi = \Pi$, we have
\begin{equation*}  
 K - \Pi = K (\Id - \Pi) = \sum_{\lambda \in \Sp(K)} \lambda \, \Theta'_\lambda
 \quad \text{ and } \quad
 \sum_{\lambda \in \Sp(K)} \Theta'_\lambda = \Id - \Pi.
\end{equation*}
We define a measure $\nu_V$ on $\Sp(K)$ by setting, for every $\lambda \in \Sp(K)$,
\begin{equation*}  
 \nu_V(\{\lambda\}) := \frac 1 N \tr \bigl( \Theta'_\lambda V \bigr) = \frac 1 N \tr \bigl( \Theta'_\lambda V \Theta'_\lambda \bigr),
\end{equation*}
and we observe that this quantity is nonnegative, since the matrix $V$ is positive semidefinite. Using Lemma~\ref{l.mean.cancellation} and the decomposition of the matrix $K - \Pi$ obtained above, we get
\begin{equation}\label{e.defect.spectral}
 \mcl D_s = \int \lambda \, \d \nu_V(\lambda),
\end{equation}
and the total mass of $\nu_V$ is
\begin{equation*}  
 \frac 1 N \tr \bigl( (\Id - \Pi) V \bigr) = \frac 1 N \tr V - \frac{1}{N^2} \, \1 \cdot V \1 \le 1,
\end{equation*}
by \eqref{e.V.bounds}. Let $E_\de$ be the matrix given by Proposition~\ref{p.concentration}, which applies to the Hamiltonian $\msf H_s$, as observed in Section~\ref{s.interpolation}. Multiplying the inequality \eqref{e.concentration} by $\Theta'_\lambda$ on both sides and taking the trace, we obtain that, for every $\lambda \in \Sp(K)$,
\begin{equation*}  
 \nu_V(\{\lambda\}) \le \frac{\Lambda}{N} \tr \Theta'_\lambda + \frac 1 N \tr \bigl( \Theta'_\lambda E_\de \bigr) \le \Lambda \, \nu(\{\lambda\}) + \ep(\{\lambda\}),
\end{equation*}
where we have set $\ep(\{\lambda\}) := \frac 1 N \tr ( \Theta'_\lambda E_\de )$, and used that $\tr \Theta'_\lambda \le \tr \Theta_\lambda$. Since the matrix~$E_\de$ is positive semidefinite, this defines a measure $\ep$ on $\Sp(K)$, whose total mass is
\begin{equation*}  
 \frac 1 N \tr \bigl( (\Id - \Pi) E_\de \bigr) \le \frac 1 N \tr E_\de \le 13 \de,
\end{equation*}
by \eqref{e.error.matrix}. We now let $\mu$ be the measure on $\Sp(K)$ such that, for every $\lambda \in \Sp(K)$,
\begin{equation*}  
 \mu(\{\lambda\}) := \min \bigl( \nu_V(\{\lambda\}), \, \Lambda \, \nu(\{\lambda\}) \bigr).
\end{equation*}
We have $\mu \le \Lambda \, \nu$, and since $\mu \le \nu_V$, the total mass of $\mu$ is at most $1$. Moreover, the measure $\nu_V - \mu$ is nonnegative, and it satisfies $\nu_V - \mu \le \ep$. Since $|\lambda| \le 1$ for every $\lambda \in \Sp(K)$, we deduce from \eqref{e.defect.spectral} that
\begin{equation*}  
 |\mcl D_s| \le \int |\lambda| \, \d \mu(\lambda) + \int |\lambda| \, \d (\nu_V - \mu)(\lambda) \le \int |\lambda| \, \d \mu(\lambda) + 13 \de,
\end{equation*}
which is \eqref{e.spectral.reduction}.
\end{proof}

\subsection{General vertex-transitive graphs}
For every integer $n \ge 1$, we set
\begin{equation}\label{e.def.return}
 \msf p_{2n}(G) := \frac 1 N \tr K^{2n} = \int \lambda^{2n} \, \d \nu(\lambda).
\end{equation}
The matrix $K$ is the transition matrix of the simple random walk on $G$. Since this matrix is invariant under the automorphisms of $G$, and since $G$ is vertex-transitive, all the diagonal entries of the matrix $K^{2n}$ are equal. The quantity $\msf p_{2n}(G)$ is therefore the probability that the simple random walk on $G$ is back at its starting point after $2n$ steps. Since each row of the matrix $K$ has exactly $z$ nonzero entries, which are all equal to $1/z$, we have
\begin{equation}\label{e.return.two}
 \msf p_2(G) = \frac 1 N \sum_{i,j \in \mcl V} K_{ij}^2 = \frac 1 z.
\end{equation}

\begin{proposition}[General estimate]\label{p.general}
For every $\be \ge 0$, $\kappa > 0$, $\de \in \{1, \frac 1 2, \frac 1 3, \ldots\}$ and every integer $n \ge 1$, we have, with $\msf p_{2n}(G)$ as defined in \eqref{e.def.return},
\begin{equation}\label{e.general.estimate}
 \bigl| F_G(\be) - F_{\SK,N}(\be) \bigr|
 \le \frac 3 2 \kappa + \frac{\be^2}{4} \Ll[ 13 \de + \Ll( \frac{5 \, \msf p_{2n}(G)}{2 \kappa \de^2} \Rr)^{\frac{1}{2n}} \Rr].
\end{equation}
\end{proposition}

\begin{proof}
We fix $s \in (0,1)$, and we let $\Lambda := 5/(2\kappa\de^2)$ and $\mu$ be the measure given by Lemma~\ref{l.reduction}. By H\"older's inequality, and since the total mass of $\mu$ is at most $1$ and $\mu \le \Lambda \, \nu$, we have
\begin{equation*}  
 \int |\lambda| \, \d \mu(\lambda)
 \le \Ll( \int \lambda^{2n} \, \d \mu(\lambda) \Rr)^{\frac{1}{2n}}
 \le \Ll( \Lambda \int \lambda^{2n} \, \d \nu(\lambda) \Rr)^{\frac{1}{2n}}
 = \bigl( \Lambda \, \msf p_{2n}(G) \bigr)^{\frac{1}{2n}}.
\end{equation*}
By \eqref{e.spectral.reduction}, we thus have
\begin{equation*}  
 |\mcl D_s| \le 13 \de + \Ll( \frac{5 \, \msf p_{2n}(G)}{2 \kappa \de^2} \Rr)^{\frac{1}{2n}}.
\end{equation*}
This bound is uniform over $s \in (0,1)$, and the estimate \eqref{e.general.estimate} thus follows from Proposition~\ref{p.interpolation}.
\end{proof}

\begin{proof}[Proof of Theorem~\ref{t.general}]
We apply Proposition~\ref{p.general} with
\begin{equation*}  
 n := 1, \qquad \kappa := z^{-1/5}, \qquad \de := \frac{1}{\lceil z^{1/5} \rceil}.
\end{equation*}
By \eqref{e.return.two}, the term between square brackets in \eqref{e.general.estimate} is then equal to
\begin{equation}\label{e.general.choice}
 13 \de + \sqrt{\frac 5 2} \, \de^{-1} z^{-2/5}.
\end{equation}
If $z = 1$, then $\de = 1$, and this quantity is $13 + \sqrt{5/2} \le 16$. If $z \ge 2$, then we have $\de \le z^{-1/5}$ and $\de^{-1} \le z^{1/5} + 1 \le (1 + 2^{-1/5}) \, z^{1/5}$, and since $\sqrt{5/2} \, (1 + 2^{-1/5}) \le 3$, the quantity in \eqref{e.general.choice} is at most $16 \, z^{-1/5}$. In both cases, the right-hand side of \eqref{e.general.estimate} is therefore at most $\frac 3 2 z^{-1/5} + 4 \be^2 z^{-1/5}$, which is \eqref{e.general}.
\end{proof}

\begin{remark}[Graphs with few short cycles]\label{r.short.cycles}
Proposition~\ref{p.general} gives better estimates than Theorem~\ref{t.general} when the return probabilities of the simple random walk decay sufficiently fast. Indeed, if $\msf p_{2n}(G) \le C z^{-n}$ for some integer $n \ge 1$ and some constant $C < +\infty$, then choosing $\kappa$ and $\de$ of the order of $z^{-n/(2n+3)}$ in \eqref{e.general.estimate} leads to an error of the order of $z^{-n/(2n+3)}$, with an implicit constant that depends on $n$, $C$ and $\be$. This is the case for the torus $G_L^D$, provided that $2n < L$. Indeed, the quantity $(2D)^{2n} \, \msf p_{2n}(G_L^D)$ is the number of closed nearest-neighbor walks of length $2n$ on the torus started from a given vertex. Since $2n < L$, such a walk cannot wind around the torus, and it therefore lifts to a closed walk of length~$2n$ on $\Z^D$. In a closed walk on $\Z^D$, for each coordinate direction, the numbers of steps in the positive and in the negative directions are equal. The steps of the walk can therefore be grouped into pairs of opposite steps. It follows that every closed walk of length $2n$ can be obtained by choosing a partition of the set of the $2n$ times into pairs, and then, for each pair, one of the $2D$ possible steps for the earlier time of the pair, the step at the later time being the opposite one. Since there are $(2n-1)!! := 1 \cdot 3 \cdots (2n-1)$ partitions of a set with $2n$ elements into pairs, we obtain that
\begin{equation*}  
 \msf p_{2n}(G_L^D) \le \frac{(2n-1)!! \, (2D)^n}{(2D)^{2n}} = \frac{(2n-1)!!}{(2D)^n}.
\end{equation*}
Choosing $n$ of the order of $\log D$ in \eqref{e.general.estimate} then leads to an error of the order of $\sqrt{\log D/D}$, provided that $L$ is larger than a constant multiple of $\log D$. The proof of Theorem~\ref{t.torus} given below relies on a different argument, which does not require any restriction on $L$.
\end{remark}

\subsection{Cartesian powers}
We now turn to the case of Cartesian powers, for which most of the eigenvalues of the matrix $K$ are much smaller than what the identity \eqref{e.return.two} alone guarantees. We recall that the Cartesian power $\Gamma^{\square D}$ of a graph $\Gamma$ is defined in the introduction.

\begin{lemma}[Spectral measure of a Cartesian power]\label{l.spectrum}
Let $\Gamma$ be a finite simple vertex-transitive graph with degree at least $1$, let $D \ge 1$ be an integer, and suppose that $G = \Gamma^{\square D}$. For every $\rho > 0$, the spectral measure $\nu$ of $K$ satisfies
\begin{equation}\label{e.spectrum.tail}
 \nu \bigl( \{ \lambda \in \Sp(K) \, : \, |\lambda| > \rho \} \bigr) \le 2 \, e^{-D\rho^2/2}.
\end{equation}
\end{lemma}

\begin{proof}
Let $\mcl V_\Gamma$ denote the vertex set of $\Gamma$, let $n_\Gamma$ denote its cardinality, let $z_\Gamma \ge 1$ denote the degree of $\Gamma$, and let $K_\Gamma$ denote the adjacency matrix of $\Gamma$ divided by $z_\Gamma$. The matrix $K_\Gamma$ is symmetric, its diagonal entries vanish, and it satisfies $\|K_\Gamma\|_\op \le 1$. Let $(\chi_k)_{1 \le k \le n_\Gamma}$ be an orthonormal basis of $\R^{\mcl V_\Gamma}$ made of eigenvectors of $K_\Gamma$, and let $\eta_1, \ldots, \eta_{n_\Gamma} \in [-1,1]$ denote the associated eigenvalues. In this proof, we view the elements of $\R^{\mcl V_\Gamma}$ and of $\R^{\mcl V}$ as real-valued functions on $\mcl V_\Gamma$ and on $\mcl V = \mcl V_\Gamma^D$ respectively. For every $k = (k_1, \ldots, k_D) \in \{1, \ldots, n_\Gamma\}^D$, we define $\chi_k \in \R^{\mcl V}$ by setting, for every $x = (x_1, \ldots, x_D) \in \mcl V$,
\begin{equation*}  
 \chi_k(x) := \prod_{j=1}^D \chi_{k_j}(x_j).
\end{equation*}
These functions form an orthonormal basis of $\R^{\mcl V}$. By the definition of the Cartesian power, the graph $G$ has degree $z = D z_\Gamma$, and for every $f \in \R^{\mcl V}$ and $x \in \mcl V$, we have
\begin{equation*}  
 (K f)(x) = \frac{1}{D z_\Gamma} \sum_{j=1}^D \sum_{y \sim x_j} f(x_1, \ldots, x_{j-1}, y, x_{j+1}, \ldots, x_D),
\end{equation*}
where the inner sum is over the neighbors $y$ of $x_j$ in the graph $\Gamma$. For $f = \chi_k$, the inner sum is equal to $z_\Gamma \, \eta_{k_j} \, \chi_k(x)$, and we thus obtain that $K \chi_k = \lambda(k) \, \chi_k$, where
\begin{equation*}  
 \lambda(k) := \frac 1 D \sum_{j=1}^D \eta_{k_j}.
\end{equation*}
The eigenvalues of $K$, counted with multiplicity, are therefore the numbers $\lambda(k)$, for $k$ ranging in $\{1, \ldots, n_\Gamma\}^D$. In other words, the measure $\nu$ is the law of $\lambda(k)$ when $k$ is chosen uniformly at random in $\{1,\ldots,n_\Gamma\}^D$, that is, the law of the average of~$D$ independent random variables which are distributed as $\zeta := \eta_{k_1}$, with $k_1$ uniformly distributed in $\{1, \ldots, n_\Gamma\}$. The random variable $\zeta$ takes values in $[-1,1]$, and it is centered, since its expectation is $n_\Gamma^{-1} \tr K_\Gamma = 0$. By the convexity of the exponential function, we have $e^{t \zeta} \le \frac{1 + \zeta}{2} e^t + \frac{1 - \zeta}{2} e^{-t}$ for every $t \in \R$, and therefore $\E[e^{t\zeta}] \le \cosh(t) \le e^{t^2/2}$. Let $\msf S_D$ denote the sum of $D$ independent copies of $\zeta$. By Markov's inequality, we have $\P(\msf S_D > D\rho) \le e^{-D\rho^2} \, \E[e^{\rho \msf S_D}] \le e^{-D\rho^2/2}$, and the same bound holds for $\P(\msf S_D < -D\rho)$. This proves \eqref{e.spectrum.tail}.
\end{proof}

\begin{proposition}[Estimate for Cartesian powers]\label{p.cartesian}
Let $\Gamma$ be a finite simple vertex-transitive graph with degree at least $1$, let $D \ge 1$ be an integer, and suppose that $G = \Gamma^{\square D}$. For every $\be \ge 0$, $\kappa > 0$, $\de \in \{1, \frac 1 2, \frac 1 3, \ldots\}$ and $\rho > 0$, we have
\begin{equation}\label{e.cartesian.estimate}
 \bigl| F_G(\be) - F_{\SK,N}(\be) \bigr|
 \le \frac 3 2 \kappa + \frac{\be^2}{4} \Ll[ 13 \de + \rho + \frac{5}{\kappa \de^2} \, e^{-D\rho^2/2} \Rr].
\end{equation}
\end{proposition}

\begin{proof}
We fix $s \in (0,1)$, and we let $\Lambda := 5/(2\kappa\de^2)$ and $\mu$ be the measure given by Lemma~\ref{l.reduction}. We decompose the integral on the right-hand side of \eqref{e.spectral.reduction} according to whether $|\lambda| \le \rho$ or $|\lambda| > \rho$. The first part is at most $\rho$, since the total mass of $\mu$ is at most $1$. Since $|\lambda| \le 1$ for every $\lambda \in \Sp(K)$ and $\mu \le \Lambda \, \nu$, the second part is at most $2 \Lambda \, e^{-D\rho^2/2}$, by Lemma~\ref{l.spectrum}. We thus have
\begin{equation*}  
 |\mcl D_s| \le 13 \de + \rho + \frac{5}{\kappa \de^2} \, e^{-D\rho^2/2}.
\end{equation*}
This bound is uniform over $s \in (0,1)$, and the estimate \eqref{e.cartesian.estimate} thus follows from Proposition~\ref{p.interpolation}.
\end{proof}

\begin{proof}[Proof of Theorem~\ref{t.cartesian}]
We fix $D \ge 3$, and we apply Proposition~\ref{p.cartesian} with
\begin{equation*}  
 \de := \frac{1}{\lceil \sqrt D \, \rceil}, \qquad \kappa := \de, \qquad \rho := \sqrt{\frac{6 \log D}{D}}.
\end{equation*}
For these choices, we have $e^{-D\rho^2/2} = D^{-3}$, and thus
\begin{equation}\label{e.spectral.choice}
 \bigl| F_{\Gamma^{\square D}}(\be) - F_{\SK,N}(\be) \bigr| \le \frac 3 2 \de + \frac{\be^2}{4} \Ll[ 13 \de + \sqrt{\frac{6 \log D}{D}} + \frac{5}{\de^3 D^3} \Rr].
\end{equation}
Since $D \ge 3$, we have $\log D \ge 1$, and therefore $\de \le D^{-1/2} \le \sqrt{\log D/D}$. Moreover, we have $\de^{-1} \le \sqrt D + 1 \le (1 + 3^{-1/2}) \sqrt D$, and $5 (1 + 3^{-1/2})^3 \le 20$, so that
\begin{equation*}  
 \frac{5}{\de^3 D^3} \le \frac{20}{D^{3/2}} \le \frac{20}{3 \sqrt D} \le \frac{20}{3} \sqrt{\frac{\log D}{D}}.
\end{equation*}
The term between square brackets in \eqref{e.spectral.choice} is thus at most $(13 + \sqrt 6 + \frac{20}{3}) \sqrt{\log D/D}$, and since $13 + \sqrt 6 + \frac{20}{3} \le 24$, we obtain \eqref{e.cartesian}.
\end{proof}

\begin{proof}[Proof of Theorem~\ref{t.torus}]
Let $D \ge 3$ and $L \ge 3$ be integers, and let $\Gamma_L$ denote the cycle of length $L$, that is, the graph with vertex set $\Z/L\Z$ in which two vertices are neighbors if and only if they differ by $\pm 1$. This graph is simple and vertex-transitive, with degree $2$, and its $D$-th Cartesian power is the graph $G_L^D$. The estimate \eqref{e.torus} is therefore a particular case of \eqref{e.cartesian}. The estimate \eqref{e.torus.limit} follows by letting $L$ tend to infinity, since $F_{\SK,L^D}(\be)$ tends to $F_\SK(\be)$.
\end{proof}

%
%
%
%
\section{Complements}\label{s.complements}

In this last section, we show that the free energy of the Edwards--Anderson model depends only weakly on the law of the couplings when the degree of the graph is large, and we prove the lower bound \eqref{e.intro.lower}. These two results do not require the graph to be vertex-transitive. Throughout the section, $G = (\mcl V, \mcl E)$ is a finite simple graph with $N$ vertices, all of which have the same degree $z \ge 1$. The definitions \eqref{e.def.HG} and \eqref{e.def.FG} make sense for every such graph. For every $e = \{i,j\} \in \mcl E$, we write $g_e := g_{ij}$ for the couplings appearing in \eqref{e.def.HG}, and $\si_e := \si_i \si_j$ for every $\si \in \Sigma_N$.

\subsection{Non-Gaussian couplings}
Let $J$ be a random variable such that
\begin{equation}\label{e.J.assumption}
 \E[J] = 0, \qquad \E \bigl[ J^2 \bigr] = 1, \qquad \E \bigl[ |J|^3 \bigr] < +\infty,
\end{equation}
and let $(J_e)_{e \in \mcl E}$ be independent copies of $J$. For every $\be \ge 0$, we define the free energy of the Edwards--Anderson model on $G$ with the couplings $(J_e)_{e \in \mcl E}$ by
\begin{equation*}  
 F_G^J(\be) := - \frac 1 N \, \E \log \sum_{\si \in \Sigma_N} \exp \Ll( \frac{\be}{\sqrt z} \sum_{e \in \mcl E} J_e \, \si_e \Rr).
\end{equation*}
When $J$ is a standard Gaussian, this is the quantity $F_G(\be)$ defined in \eqref{e.def.FG}. For the Sherrington--Kirkpatrick model, the fact that the limit free energy is the same for all centered couplings with unit variance was shown in \cite{carmona2006universality} under the additional assumption of a finite third moment, and in \cite{chatterjee2005simple} without this assumption. The next proposition is obtained by the classical argument that consists in replacing the couplings one at a time, as in \cite{chatterjee2005simple}.

\begin{proposition}[Non-Gaussian couplings]\label{p.universality}
For every random variable $J$ satisfying \eqref{e.J.assumption} and every $\be \ge 0$, we have
\begin{equation}\label{e.universality}
 \bigl| F_G^J(\be) - F_G(\be) \bigr| \le \frac{\be^3}{12 \sqrt z} \Ll( \E \bigl[ |J|^3 \bigr] + 2 \Rr).
\end{equation}
\end{proposition}

\begin{proof}
For every $y = (y_e)_{e \in \mcl E} \in \R^{\mcl E}$, we set
\begin{equation*}  
 \Phi(y) := \frac 1 N \log \sum_{\si \in \Sigma_N} \exp \Ll( \sum_{e \in \mcl E} y_e \, \si_e \Rr).
\end{equation*}
The function $\Phi$ is smooth. For every $e \in \mcl E$, its first three derivatives with respect to $y_e$, multiplied by $N$, are the first three cumulants of the random variable $\si_e$ under the probability measure on $\Sigma_N$ whose density is proportional to $\si \mapsto \exp(\sum_{e'} y_{e'} \si_{e'})$. Since $\si_e$ takes values in $\{-1,1\}$, these cumulants are $\al$, $1 - \al^2$ and $-2 \al (1-\al^2)$ respectively, where $\al \in [-1,1]$ denotes the mean of $\si_e$ under this measure. In particular, for every $e \in \mcl E$, we have
\begin{equation}\label{e.Phi.derivatives}
 \bigl| \dr_{y_e} \Phi \bigr| \le \frac 1 N, \qquad
 \bigl| \dr_{y_e}^2 \Phi \bigr| \le \frac 1 N, \qquad
 \bigl| \dr_{y_e}^3 \Phi \bigr| \le \frac 1 N.
\end{equation}
We assume that the families $(g_e)_{e \in \mcl E}$ and $(J_e)_{e \in \mcl E}$ are independent, and we set $b := \be/\sqrt z$, so that
\begin{equation*}  
 F_G^J(\be) = - \E \bigl[ \Phi \bigl( (b J_e)_{e \in \mcl E} \bigr) \bigr]
 \quad \text{ and } \quad
 F_G(\be) = - \E \bigl[ \Phi \bigl( (b g_e)_{e \in \mcl E} \bigr) \bigr].
\end{equation*}
We enumerate the edges of $G$ as $e_1, \ldots, e_M$, with $M := |\mcl E| = Nz/2$, and for every $k \in \{0,\ldots,M\}$, we let $Y^k \in \R^{\mcl E}$ be the random vector whose coordinate indexed by $e_l$ is $b J_{e_l}$ if $l \le k$, and $b g_{e_l}$ if $l > k$. We thus have
\begin{equation}\label{e.telescope}
 F_G(\be) - F_G^J(\be) = \sum_{k=1}^M \Ll( \E \bigl[ \Phi(Y^k) \bigr] - \E \bigl[ \Phi(Y^{k-1}) \bigr] \Rr).
\end{equation}
We fix $k \in \{1,\ldots,M\}$, and we let $\hat Y^k$ denote the random vector obtained from $Y^k$ by setting the coordinate indexed by $e_k$ to zero. The vectors $Y^k$ and $Y^{k-1}$ only differ in the coordinate indexed by $e_k$, which is $b J_{e_k}$ for the former and $b g_{e_k}$ for the latter. By Taylor's formula and \eqref{e.Phi.derivatives}, we have
\begin{equation*}  
 \Ll| \Phi(Y^k) - \Phi(\hat Y^k) - b J_{e_k} \, \dr_{y_{e_k}} \Phi(\hat Y^k) - \frac{b^2 J_{e_k}^2}{2} \, \dr_{y_{e_k}}^2 \Phi(\hat Y^k) \Rr| \le \frac{b^3 |J_{e_k}|^3}{6N},
\end{equation*}
and the same inequality holds with $Y^k$ and $J_{e_k}$ replaced by $Y^{k-1}$ and $g_{e_k}$ respectively. The random variables $J_{e_k}$ and $g_{e_k}$ are independent of $\hat Y^k$, and they have the same mean and the same variance. Taking the expectation in these two inequalities, which is licit by \eqref{e.J.assumption} and \eqref{e.Phi.derivatives}, we thus obtain that
\begin{equation*}  
 \Ll| \E \bigl[ \Phi(Y^k) \bigr] - \E \bigl[ \Phi(Y^{k-1}) \bigr] \Rr| \le \frac{b^3}{6N} \Ll( \E \bigl[ |J|^3 \bigr] + \E \bigl[ |g_{e_k}|^3 \bigr] \Rr).
\end{equation*}
Since $\E[|g_{e_k}|^3] = 2 \sqrt{2/\pi} \le 2$ and $M b^3/(6N) = \be^3/(12 \sqrt z)$, summing over $k$ and using \eqref{e.telescope} yields \eqref{e.universality}.
\end{proof}

Combining Proposition~\ref{p.universality} with Theorem~\ref{t.torus}, we obtain for instance that, for all integers $D \ge 3$ and $L \ge 3$ and every $\be \ge 0$, with $N := L^D$,
\begin{equation*}  
 \bigl| F_{G_L^D}^J(\be) - F_{\SK,N}(\be) \bigr|
 \le \Ll( \frac 3 2 + 6 \be^2 \Rr) \sqrt{\frac{\log D}{D}} + \frac{\be^3}{12 \sqrt{2D}} \Ll( \E \bigl[ |J|^3 \bigr] + 2 \Rr).
\end{equation*}

\subsection{A lower bound on the free energy}
We now turn to the lower bound \eqref{e.intro.lower}. It is a consequence of the following more precise statement.

\begin{proposition}[Lower bound]\label{p.lower}
Let $g$ be a standard Gaussian random variable. For every $\be \ge 0$, we have
\begin{equation}\label{e.lower}
 F_G(\be) \ge - \log 2 - \frac z 2 \, \E \log \cosh \Ll( \frac{\be g}{\sqrt z} \Rr).
\end{equation}
Moreover, there exists a universal constant $C < +\infty$ such that, for every $\be \ge 0$,
\begin{equation}\label{e.lower.expansion}
 \frac z 2 \, \E \log \cosh \Ll( \frac{\be g}{\sqrt z} \Rr) \le \frac{\be^2}{4} - \frac{\be^4}{8z} + \frac{C \be^6}{z^2}.
\end{equation}
\end{proposition}

\begin{proof}
For every $e \in \mcl E$, we write $t_e := \tanh(\be g_e/\sqrt z)$, and we set
\begin{equation*}  
 \msf Y := \frac{1}{2^N} \sum_{\si \in \Sigma_N} \prod_{e \in \mcl E} (1 + \si_e t_e).
\end{equation*}
Since $\si_e \in \{-1,1\}$, we have $\exp(\be g_e \si_e/\sqrt z) = \cosh(\be g_e/\sqrt z) \, (1 + \si_e t_e)$ for every $\si \in \Sigma_N$ and $e \in \mcl E$, and therefore
\begin{equation}\label{e.high.temperature}
 \sum_{\si \in \Sigma_N} \exp \bigl( \be H_G(\si) \bigr) = 2^N \, \msf Y \prod_{e \in \mcl E} \cosh \Ll( \frac{\be g_e}{\sqrt z} \Rr).
\end{equation}
The random variables $(t_e)_{e \in \mcl E}$ are independent, they take values in $(-1,1)$, and they are centered, since the law of $g_e$ is symmetric. The random variable $\msf Y$ is therefore positive, and its expectation is $1$. By Jensen's inequality, we thus have $\E \log \msf Y \le \log \E[\msf Y] = 0$. Taking the logarithm and then the expectation in \eqref{e.high.temperature}, and recalling that $|\mcl E| = Nz/2$, we obtain \eqref{e.lower}.

We now turn to the proof of \eqref{e.lower.expansion}. The function $y \mapsto \log \cosh(y)$ is even and smooth, its derivatives of order two and four at the origin are $1$ and $-2$ respectively, and its sixth derivative is bounded, since it is a polynomial function of $\tanh(y)$. By Taylor's formula, there exists a constant $C' < +\infty$ such that, for every $y \in \R$,
\begin{equation*}  
 \log \cosh(y) \le \frac{y^2}{2} - \frac{y^4}{12} + C' y^6.
\end{equation*}
Since $\E[g^2] = 1$, $\E[g^4] = 3$ and $\E[g^6] = 15$, we deduce that
\begin{equation*}  
 \frac z 2 \, \E \log \cosh \Ll( \frac{\be g}{\sqrt z} \Rr) \le \frac{\be^2}{4} - \frac{\be^4}{8z} + \frac{15 \, C' \be^6}{2 z^2},
\end{equation*}
which is \eqref{e.lower.expansion}.
\end{proof}

\medskip

\small

\bibliographystyle{plain}
\bibliography{EA}

\end{document}